\documentclass[11pt,a4paper]{article}

\usepackage[utf8]{inputenc}
\usepackage[T1]{fontenc}
\usepackage[italian,english]{babel}
\usepackage{newtxtext,newtxmath}

\usepackage[a4paper,top=2.6cm,bottom=2.6cm,left=2.6cm,right=2.6cm]{geometry}
\usepackage{amsmath,mathtools}   
\usepackage{graphicx}
\usepackage{booktabs}
\usepackage{tabularx}
\usepackage{array}
\usepackage{multirow}
\usepackage{caption}
\usepackage{float}
\usepackage{enumitem}
\usepackage{microtype}
\usepackage{xcolor}
\usepackage{tikz}                
\usetikzlibrary{shapes.geometric,arrows.meta,positioning,calc,patterns}
\usepackage{pgfplots}            
\pgfplotsset{compat=1.18}
\usepgfplotslibrary{groupplots}
\usepackage{xurl}                
\usepackage[hidelinks]{hyperref}
\hypersetup{
  pdfauthor={Silvia Alonzo},
  pdftitle={A Human-in-the-Loop LLM-Expert Pipeline for Formulating Operations Research Problems}
}

\definecolor{greydark}{HTML}{4D4D4D}
\definecolor{greymid}{HTML}{808080}
\definecolor{greylight}{HTML}{B3B3B3}
\definecolor{greypale}{HTML}{E6E6E6}
\definecolor{gridgrey}{HTML}{CCCCCC}
\pgfplotsset{
  bwbase/.style={
    axis lines=left,
    axis line style={black, line width=0.8pt, -},
    tick align=outside,
    ymajorgrids, grid style={gridgrey, line width=0.4pt},
    label style={font=\small},
    tick label style={font=\scriptsize},
    legend style={draw=none, fill=none, font=\scriptsize},
  },
  bwbar/.style={draw=black, line width=0.8pt, bar shift=0pt},
}

\setlist{itemsep=0.25em,topsep=0.4em,parsep=0pt}
\newcolumntype{L}[1]{>{\raggedright\arraybackslash}p{#1}}
\newcolumntype{C}[1]{>{\centering\arraybackslash}p{#1}}

\newenvironment{sommario}[1]
  {\begin{center}\small\textbf{\large #1}\end{center}%
   \begin{quotation}\small\noindent\ignorespaces}
  {\end{quotation}\medskip}

\title{\bfseries A Human-in-the-Loop LLM--Expert Pipeline\\
for Formulating Operations Research Problems\\[0.35em]
\large Framework Design and Experimental Evaluation\\
with Human Time as the Primary Variable}

\author{Silvia Alonzo\\[0.2em]
\normalsize Department of Computer, Control and Management Engineering\\
\normalsize Sapienza University of Rome\\
\normalsize \texttt{silvia.alonzo@uniroma1.it}}

\date{}

\begin{document}
\maketitle

\begin{sommario}{Abstract}
The ability of Large Language Models (LLMs) to interpret natural language and generate code
now makes part of the formulation of Operations Research problems amenable to automation.
However, a structural limitation remains: a plausible and executable output does not
guarantee that the mathematical model represents the original problem. This study designs
and experimentally evaluates a hybrid LLM--expert pipeline that treats \emph{human time} as
a quantity to be minimized at a given level of accuracy, rather than as an implicit
variable. The framework organizes the process into five stages (text enrichment, modeling
and review, code generation with \emph{self-repair}, independent programmatic validation,
and learning through dual memory) and governs the transfer of control to the expert through
explicit \emph{handoff} rules derived from the error taxonomies documented in the
literature. Five metrics make the trade-off measurable: accuracy $A$, human time $T$,
efficiency $E=A/T$, stage-specific \emph{handoff} rate $H_s$, and correction cost $C$.

The evaluation uses twenty original IP and MILP problems spanning ten domains and two
difficulty levels, each with a certified optimum, and compares seven configurations: the
expert alone, three autonomous LLMs from different capability and cost tiers, and the three
corresponding hybrid pipelines. The expert alone achieves 95\% accuracy in 1,400 minutes;
the autonomous models range from 30\% to 100\%; the hybrid pipeline brings all three
configurations to 100\%, with no human intervention for the frontier model and 50 and 120
minutes for the intermediate and economical models, respectively, corresponding to 3.6\%
and 8.6\% of the human baseline. A paired ablation on five additional problems shows that
access to accumulated corrections reduces human time by 71.4\% and \emph{handoffs} by 75\%
at equal accuracy. An application to a real planning case, in which the objective,
constraints, and data are not fully specified, completes the evaluation from the
perspective of transferability. The central contribution is an explicit allocation of tasks
between model and expert: automation handles the repetitive and verifiable part of
formulation, while the expert addresses the points at which domain judgment is decisive.
This division, operationalized through \emph{handoff} rules, combines the speed of the former
with the reliability of the latter.

\end{sommario}

\clearpage
\section{Introduction}
\label{sec:intro}

The bottleneck of applied optimization is not computation but \emph{formulation}.
Commercial and open-source solvers can solve problems with thousands of variables in a few
seconds and are often free or inexpensive; translating a situation described in words, with
its ambiguities, exceptions, and implicit constraints, into a correct mathematical model
instead requires specialized expertise that many organizations do not possess internally.
This gap between the business problem and the model that could solve it defines the real cost
of applied optimization.

Large Language Models (LLMs) have made this gap appear suddenly bridgeable. Systems such as
OptiMUS (AhmadiTeshnizi et al., 2024), Chain-of-Experts (Xiao et al., 2024), and OR-LLM-Agent
(Zhang et al., 2025) have shown that end-to-end automation of formulation is possible, with
accuracy levels that would have seemed unrealistic only a few years ago. Yet a documented
crack remains: these systems may produce plausible but incorrect formulations without
signaling the error. The model returns credible numbers, professionally formatted and
accompanied by a convincing explanation, both when it is right and when it is wrong. A
plausible but incorrect solution is operationally worse than no solution because it induces
misplaced confidence precisely among users who are least equipped to verify it.

In light of this evidence, both extreme positions are inadequate. The techno-optimism that
sees LLMs as an imminent replacement for experts is contradicted by the most demanding
benchmarks; dismissing them as unsuitable overlooks the fact that they produce correct
formulations for a substantial share of problems in a fraction of human time. A useful
division of labor rests on three complementary pillars: the LLM interprets natural language
and produces an initial formulation, the solver guarantees rigor and optimality, and the
expert supplies domain context and the validation that neither of the other two can provide
alone. The operational question is therefore not ``machine or human,'' but \emph{where},
along the chain from problem to solution, human intervention should occur and \emph{how
much} it costs.

It is on this second term that the literature stops. Existing hybrid systems assume the
presence of an expert but do not time their contribution; they show that collaboration works
without quantifying its cost. Expert time, the scarcest and most expensive resource in the
entire process, remains an implicit variable that is neither measured nor optimized.

\subsection*{Research question}

The study is guided by the following question:

\begin{quote}
\emph{Which human--LLM collaboration configuration minimizes the human time required, at a
given level of solution accuracy, to formulate and solve Operations Research problems?}
\end{quote}

The asymmetry of the formulation is deliberate. The aim is not to maximize accuracy at any
cost, an already crowded field in which automated systems compete with one another, but to
treat human time as a quantity to be minimized subject to an acceptable accuracy threshold.
The rationale is economic: solver computation costs fractions of a second, an LLM call costs
cents, whereas experts are costly and their time dominates any realistic budget. The
adoptability of an optimization system depends less on an additional tenth of a percentage
point of optimality than on its ability to produce reliable solutions with limited human
intervention.

The comparison involves three scenarios representing key points in the configuration space.
In \textbf{Scenario A}, an analyst formulates and solves the problem without LLM assistance:
this is the human baseline, with maximum time commitment. In \textbf{Scenario B}, three
models from different capability and cost tiers solve the problems autonomously, without
human intervention or correction cycles: this is the zero-human-time baseline, whose
accuracy depends entirely on the model. \textbf{Scenario C} is the proposed
human-in-the-loop pipeline, in which the LLM, solver, and expert collaborate according to
explicit \emph{handoff} rules designed to invoke human intervention only where needed.

A \emph{handoff} is the point within a stage at which control passes from automation to the
expert; the \emph{handoff rule} is the criterion that determines when this transfer must
occur; the \emph{handoff rate} measures its frequency.

\subsection*{Contributions}

The study makes four contributions.

\begin{enumerate}[label=(\roman*)]
\item \textbf{A metric framework for human--LLM collaboration.} Five operational metrics
make measurable what the literature has left implicit: accuracy ($A$), human time ($T$),
efficiency ($E=A/T$), stage-specific \emph{handoff} rate ($H_s$), and correction cost ($C$).
Human time becomes the primary optimization variable, with an operational definition and a
measurement protocol.

\item \textbf{A five-stage pipeline guided by error diagnosis.} Each point of human
intervention is located not by intuition but in correspondence with the stages in which
benchmarks document the most frequent model failures: the failure taxonomy becomes the
design principle for the \emph{handoff} rules.

\item \textbf{A cumulative feedback mechanism for the OR domain.} The dual episodic and
semantic memory proposed by Lyu et al.\ (2026) for automated judges is adapted to model
formulation: expert corrections become reusable principles for future problems sharing the
same pattern.

\item \textbf{Validation across heterogeneous problem classes.} The comparison
covers twenty IP and MILP problems from ten domains, a paired ablation on five additional
instances, and a real planning case. It extends evidence on human--AI complementarity beyond
the single domain studied in prior work.
\end{enumerate}

The remainder of the paper is organized as follows. Section~\ref{sec:related_work} reviews the
state of the art and isolates the gaps addressed. Section~\ref{sec:framework} formalizes the
pipeline, the \emph{handoff} rules, the metrics, and the hypotheses.
Section~\ref{sec:protocol} describes the experimental protocol.
Section~\ref{sec:results} compares the seven configurations and tests hypotheses H1--H4.
Section~\ref{sec:memory} isolates the effect of dual memory through ablation and tests H5.
Section~\ref{sec:case_study} applies the pipeline to a real case. Section~\ref{sec:discussion}
discusses implications, limitations, and future research directions.
\section{Related work and positioning}
\label{sec:related_work}

The literature on the use of LLMs in Operations Research has developed along three parallel
directions: a \emph{diagnostic} stream, which documents where and why models fail; an
\emph{architectural} stream, which compensates for those limitations through multi-agent
systems; and an \emph{empirical} stream, which measures what happens when humans, LLMs, and
solvers work together. Separately, these streams have produced all the ingredients of a
hybrid pipeline, but none has combined them into a single operational proposal or placed
expert time at its center.

\subsection{Diagnostic benchmarks: from the reasoning deficit to a failure map}

NL4Opt (Ramamonjison et al., 2022a, 2022b) framed the translation from natural language to a
mathematical model as a learning task, showing good performance by a general-purpose model
on very small instances: slightly more than two variables and fewer than three constraints
on average. ORQA (Mostajabdaveh et al., 2025) instead evaluates structural understanding on
1,513 instances across twenty domains. The best model reaches $0.772$, compared with $0.93$
for the human expert; the gap is particularly evident in questions requiring domain
knowledge and model construction, and explicit step-by-step reasoning does not close it.

OR-LLM-Bench (Gao et al., 2026) adopts \emph{forward engineering}: it first generates a
coherent mathematical structure, solves it with a solver, and only then produces the natural
language description. The benchmark identifies an \emph{effective context limit}, beyond
which accuracy collapses because the model cannot preserve the logical state, and
distinguishes \emph{modeling}, the recognition of structure, from \emph{translating}, the
association of numerical coefficients. With numerous and dense data, the latter ability
degrades most sharply, indicating that verification of numerical \emph{binding} is a useful
point for human intervention.

ConstraintBench (Tso et al., 2026) instead evaluates direct solution generation on 200
solver-certified problems. The best model reaches 65\% feasibility; among feasible
solutions, average objective quality ranges from 89\% to 96\% of the optimum, whereas no
model exceeds 30\% on the joint metric. Moreover, every model sometimes reports an
objective value different from that produced by its own decisions. Independent validation
is therefore a structural requirement. The taxonomy of 4,314 violations reported in
Table~\ref{tab:taxonomy} associates each error class with the stage at which it can be
intercepted and guides the placement of the controls in Section~\ref{sec:framework}.

\begin{table}[htbp]
\centering
\caption{ConstraintBench failure taxonomy (Tso et al., 2026) and the pipeline stage at
which each category is intercepted.}
\label{tab:taxonomy}
\small
\begin{tabularx}{\textwidth}{@{}l L{4.1cm} c X@{}}
\toprule
\textbf{Cat.} & \textbf{Description} & \textbf{Share} & \textbf{Interception point} \\
\midrule
1 & Structural misunderstanding & 64\% & Stage 1: text enrichment before formulation \\
2 & Entity hallucination & 16\% & Stage 2: validation of the generated model \\
3 & Reasoning about specific constraints & 14\% & Stage 2: validation of the generated model \\
4 & Threshold violations (\emph{near-misses}) & 2\% & Stage 3: automated repair \\
\bottomrule
\end{tabularx}
\end{table}

\subsection{Agentic frameworks and the ceiling of automation}

The architectural response to the \emph{reasoning deficit} has taken the form of multi-agent
systems. OptiMUS (AhmadiTeshnizi et al., 2024) delegates formulation, code generation, and
debugging to dedicated modules and links each constraint only to the subset of variables and
parameters it concerns in order to contain \emph{context overflow}; Chain-of-Experts (Xiao
et al., 2024) assigns each phase to a different agent, at the cost of high coordination
overhead and downstream error propagation; ORLM (Huang et al., 2025) follows the opposite
approach by training an open-source model specifically for Operations Research, outperforming
proprietary models on the formulation task.

OR-LLM-Agent (Zhang et al., 2025) represents the culmination of this line of work and
provides the architectural skeleton adopted here. A first module translates the problem into
an explicit mathematical model through stepwise reasoning; a second converts it into Python
code for the solver. Passing through the mathematical model before generating code is not an
arbitrary choice: requesting code directly encourages the model to compress its reasoning
and therefore make more errors. Downstream, a dedicated component executes the code in a
protected environment and activates two nested cycles: \emph{self-repair} intercepts
execution errors and corrects the code for up to three attempts; \emph{self-verification}
returns upstream, revises the mathematical model, and regenerates the code if those attempts
fail.

On 83 problems with verified solutions, the system reaches 85.54\% accuracy, compared with
77.1\% for the same model used alone. The authors' analysis nevertheless shows that the same
architecture, when applied to a weak model, produces no improvement: orchestration amplifies
a strong model but does not replace it. Above all, one question remains outside the system's
scope: what happens when it is wrong. An accuracy of 85\% means that approximately one
problem in seven is solved incorrectly, and users cannot know in advance whether their own
problem falls within that fraction.

\subsection{Complementarity and cumulative feedback}

\emph{Complementary team performance} (Bansal et al., 2021) requires the human+AI team to
outperform both the human and the AI used separately. Yet automated explanations may
increase trust even when the recommendation is wrong: humans add value when they can
\emph{verify}, not when they are simply asked to trust.

Duan, Hu, and Jiang (2025) quantify the cost of eliminating the solver: assigning the
calculation end-to-end to an LLM rather than to a stochastic solver entails 32.1\% higher
costs. Baek et al.\ (2026), on more than one thousand instances, instead show that human+AI
teams achieve higher profits than either humans or AI used alone: the LLM captures demand
changes, the solver guarantees precision, and the human validates assumptions and supplies
context. Both studies, however, concern inventory management and do not measure expert time.

MemAlign (Lyu et al., 2026) makes feedback cumulative without retraining through dual memory:
Semantic Memory distills generalizable principles, while Episodic Memory preserves concrete
examples of difficult cases. The mechanism combines context-retrieved knowledge, as in
\emph{retrieval-augmented generation} (Lewis et al., 2020), with reflection on past errors,
as in Reflexion (Shinn et al., 2023). This study adapts it to optimization model formulation:
expert corrections are the sole source of principles, abstracted by \emph{pattern} so that
they can reduce the work required on future instances. Hypothesis H5 tests this effect.

\subsection{Research gaps and positioning}

The literature has developed all the relevant components separately without integrating them
into a single architecture. OR-LLM-Agent shows that automation reaches 85\% accuracy but does
not address the remaining 15\%. ConstraintBench provides a failure map but does not translate
it into an architecture. Duan and Baek show that collaboration works, but in a single domain
and without measuring the cost of intervention. Memory mechanisms exist but were developed
for other tasks. Table~\ref{tab:gap} summarizes the gaps and how this study addresses them.

\begin{table}[htbp]
\centering
\caption{Gaps in the literature and contributions of this study.}
\label{tab:gap}
\small
\begin{tabularx}{\textwidth}{@{}X X@{}}
\toprule
\textbf{Gap} & \textbf{How it is addressed} \\
\midrule
No framework formalizes the trade-off between accuracy and human time in OR pipelines.
& Five operational metrics ($A$, $T$, $E=A/T$, $H_s$, $C$), with human time as the primary
optimization variable. \\
\addlinespace
The failure taxonomy exists but has not been translated into operational design criteria for
hybrid pipelines.
& The four categories guide stage-specific \emph{handoff} points
(Table~\ref{tab:taxonomy}). \\
\addlinespace
Empirical evidence on human+AI complementarity is limited to a single domain.
& Extension to ten application domains through a controlled corpus of IP and MILP problems,
complemented by a real case. \\
\addlinespace
Existing benchmarks exclude the human role and human time from the pipeline.
& Explicit recording of human time by stage and use as the primary variable in the search
for the efficient frontier in the $(A,T)$ plane. \\
\addlinespace
MemAlign's dual memory was proposed for automated judges and has never been applied to OR.
& Adaptation of the mechanism to Stage 5, with the human expert as the sole source of
principles, and evaluation through a paired ablation of the reduction in human work. \\
\bottomrule
\end{tabularx}
\end{table}

The proposal belongs to the tradition of \emph{hybrid intelligence} and human-in-the-loop
systems (Dellermann et al., 2019; Mosqueira-Rey et al., 2023) and, with respect to the logic
for activating the expert, to the \emph{learning to defer} paradigm, in which a system
determines when to retain autonomy and when to defer a decision to an expert (Mozannar and
Sontag, 2020).
\section{The framework: a five-stage HITL pipeline}
\label{sec:framework}

\subsection{From literature gaps to design principles}

Five principles, each rooted in a finding from Section~\ref{sec:related_work}, guide the entire
design and make the framework a consequence of the collected evidence rather than a set of
arbitrary choices.

\begin{enumerate}[label=\textbf{P\arabic*.},leftmargin=2.6em]
\item \textbf{Verify, do not trust.} Two apparently authoritative sources of information
cannot be treated as proof of correctness. The first is the model output: every model
occasionally reports an objective value different from the one actually produced by its
decisions. The second is the benchmark label: manually annotated datasets may contain errors
even in their reference solutions. Correctness must therefore be reconstructed from scratch
by recalculating the objective and constraints on the original problem model. Independent
validation is a structural requirement, not an optional addition.
\item \textbf{Intervene at the right point.} The failure taxonomy is operational rather than
merely descriptive and provides the criterion for locating human intervention along the
process.
\item \textbf{Allocate human effort where it is most valuable.} The distinction between
\emph{modeling} and \emph{translating} indicates that the model captures the logical structure
reasonably well but may associate numbers incorrectly. Expert review is therefore more
valuable for focused and rapid verification of numerical \emph{binding} than for conceptual
rewriting.
\item \textbf{Treat human time as the primary quantity.} Studies on complementarity show that
collaboration works, but they do not measure expert time, leaving unobserved the variable that
determines whether a hybrid system is sustainable.
\item \textbf{Make feedback cumulative.} An expert correction can be abstracted into a
principle that can be reused on future problems with the same pattern, turning the cost of
human intervention into potentially cumulative knowledge rather than work exhausted on the
current problem.
\end{enumerate}

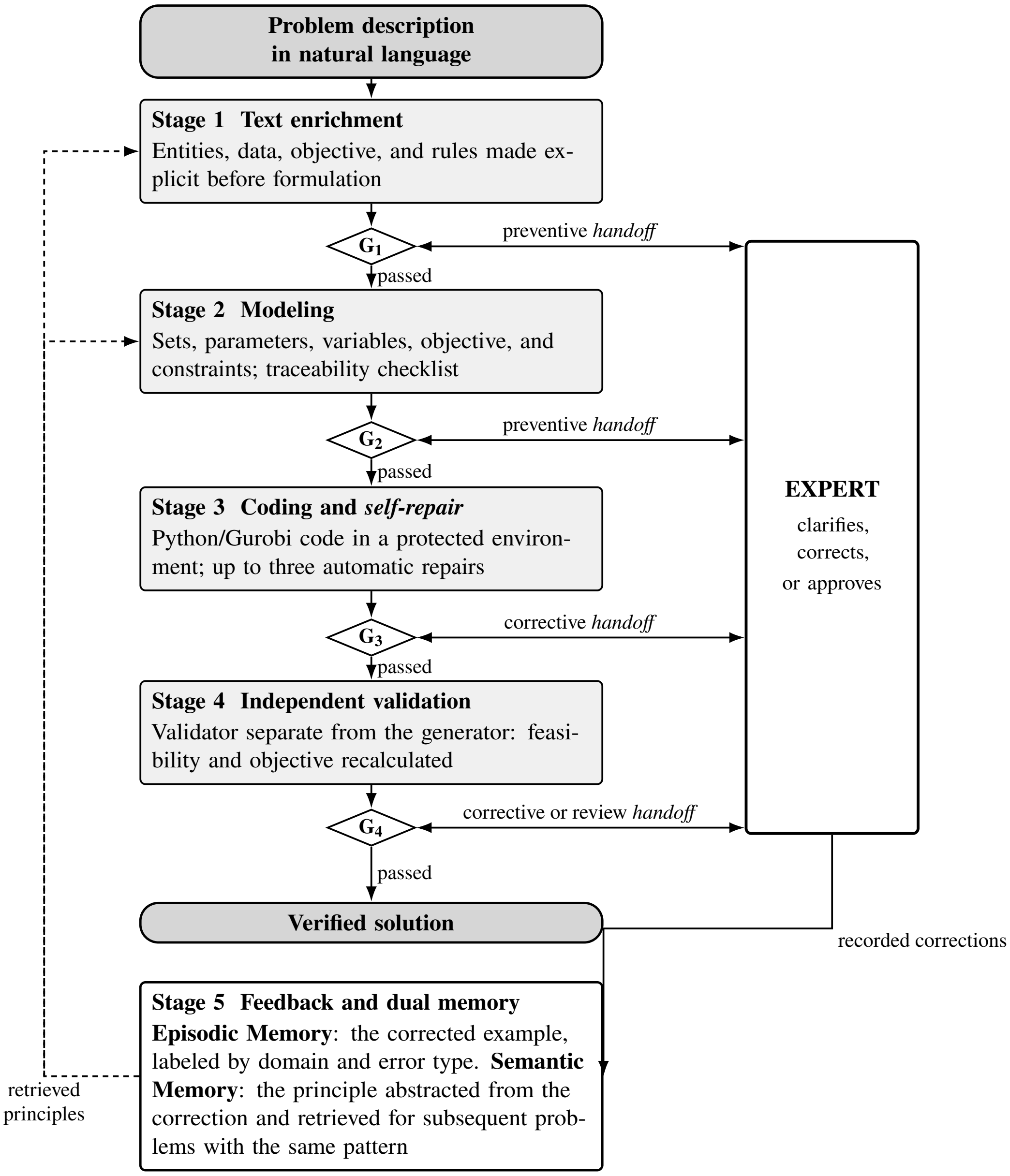
\begin{figure}[htbp]
\centering
\begin{tikzpicture}[
  x=1cm, y=1cm,
  stadio/.style  = {draw=black, line width=0.7pt, fill=black!6, rounded corners=2pt,
                    text width=6.0cm, align=left, inner sep=4.5pt, font=\footnotesize},
  io/.style      = {draw=black, line width=0.9pt, fill=black!16, rounded corners=7pt,
                    text width=6.0cm, align=center, inner sep=4.5pt,
                    font=\footnotesize\bfseries},
  gate/.style    = {draw=black, line width=0.7pt, fill=white, diamond, aspect=2.4,
                    inner sep=1.2pt, align=center, font=\scriptsize\bfseries},
  esperto/.style = {draw=black, line width=1.1pt, fill=white, rounded corners=2pt,
                    text width=2.0cm, align=center, inner sep=5pt, font=\footnotesize,
                    minimum height=8.1cm},
  memoria/.style = {draw=black, line width=0.9pt, fill=white, rounded corners=2pt,
                    text width=6.0cm, align=left, inner sep=4.5pt, font=\footnotesize},
  fr/.style      = {-{Latex[length=2.1mm,width=1.5mm]}, line width=0.7pt},
  frbi/.style    = {{Latex[length=2.1mm,width=1.5mm]}-{Latex[length=2.1mm,width=1.5mm]},
                    line width=0.7pt},
  frdash/.style  = {-{Latex[length=2.1mm,width=1.5mm]}, line width=0.7pt, dashed,
                    dash pattern=on 2.2pt off 1.8pt},
  et/.style      = {font=\scriptsize, above, inner sep=1.5pt},
  eok/.style     = {font=\scriptsize, right, inner sep=2pt}
]

\node[io]     (in)  at (0,  1.50) {Problem description\\in natural language};

\node[stadio] (s1)  at (0,  0.00)
  {\textbf{Stage 1 \ Text enrichment}\\[1pt]
   Entities, data, objective, and rules made explicit before formulation};
\node[gate]   (g1)  at (0, -1.30) {G\textsubscript{1}};

\node[stadio] (s2)  at (0, -2.60)
  {\textbf{Stage 2 \ Modeling}\\[1pt]
   Sets, parameters, variables, objective, and constraints; traceability checklist};
\node[gate]   (g2)  at (0, -3.95) {G\textsubscript{2}};

\node[stadio] (s3)  at (0, -5.30)
  {\textbf{Stage 3 \ Coding and \emph{self-repair}}\\[1pt]
   Python/Gurobi code in a protected environment; up to three automatic repairs};
\node[gate]   (g3)  at (0, -6.65) {G\textsubscript{3}};

\node[stadio] (s4)  at (0, -7.95)
  {\textbf{Stage 4 \ Independent validation}\\[1pt]
   Validator separate from the generator: feasibility and objective recalculated};
\node[gate]   (g4)  at (0, -9.25) {G\textsubscript{4}};

\node[io]     (out) at (0, -10.55) {Verified solution};

\node[esperto] (ex) at (6.3, -5.28)
  {\textbf{EXPERT}\\[4pt]
   \scriptsize clarifies,\\[1pt] corrects,\\[1pt] or approves};

\draw[fr] (in) -- (s1);
\draw[fr] (s1) -- (g1);
\draw[fr] (g1) -- node[eok] {passed} (s2);
\draw[fr] (s2) -- (g2);
\draw[fr] (g2) -- node[eok] {passed} (s3);
\draw[fr] (s3) -- (g3);
\draw[fr] (g3) -- node[eok] {passed} (s4);
\draw[fr] (s4) -- (g4);
\draw[fr] (g4) -- node[eok] {passed} (out);

\draw[frbi] (g1.east) -- node[et] {preventive \emph{handoff}}    (g1.east -| ex.west);
\draw[frbi] (g2.east) -- node[et] {preventive \emph{handoff}}    (g2.east -| ex.west);
\draw[frbi] (g3.east) -- node[et] {corrective \emph{handoff}}    (g3.east -| ex.west);
\draw[frbi] (g4.east) -- node[et] {corrective or review \emph{handoff}}    (g4.east -| ex.west);

\node[memoria] (s5) at (0, -12.65)
  {\textbf{Stage 5 \ Feedback and dual memory}\\[1pt]
   \textbf{Episodic Memory}: the corrected example, labeled by domain and error type.
   \textbf{Semantic Memory}: the principle abstracted from the correction and retrieved for
   subsequent problems with the same pattern};

\draw[fr]     (ex.south) -- ++(0,-1.28)
                node[pos=0.98, below right, font=\scriptsize, inner sep=2pt]
                  {recorded corrections} -| (s5.east);
\draw[frdash] (s5.west) -- ++(-1.30,0)
                node[pos=1, below, font=\scriptsize, inner sep=2pt, align=center]
                  {retrieved\\principles} |- (s1.west);
\draw[frdash] ([xshift=-1.30cm]s5.west) |- (s2.west);

\end{tikzpicture}
\caption{The five-stage HITL pipeline. The automated flow proceeds along the left column;
after each stage, a \emph{gate} determines whether to continue or transfer control to the
expert, with the handoff type shown on the arrow. Stage 5 records corrections and returns
them to the understanding and modeling stages.}
\label{fig:pipeline}
\end{figure}

The pipeline structure and its metrics follow from these principles. Figure~\ref{fig:pipeline}
provides an overview.

\subsection{The five stages}

The pipeline transforms a natural-language description into a verified solution. It builds
on the core of OR-LLM-Agent, namely mathematical modeling, coding, and execution with
automatic repair, and adds controls and human interventions at critical points. In each of
the four operational stages, a \emph{gate} determines whether the output may proceed. The
expert therefore does not review every response, but intervenes only when automation cannot
resolve an anomaly or when a precautionary rule requires review.

\paragraph{Stage 1: text enrichment.}
The first stage acts before formulation and prevents structural misunderstanding, which
accounts for 64\% of violations. This error often arises when the text leaves implicit what
a domain expert would take for granted. The gate verifies that entities, data, objective,
and operating rules are identified, understandable, and coherent. Implicit but unambiguous
elements are made explicit automatically and the check is repeated. If required information
is missing or an interpretive choice is needed, a preventive handoff asks the expert to
clarify the issue before formulation. In this way, ambiguity does not propagate to the model
and code, where it would be more costly to correct.

\paragraph{Stage 2: modeling and expert review.}
The LLM translates the description into an explicit model, defining sets, parameters,
variables, objective, and constraints before generating code. Separating the two steps
prevents direct program generation from compressing the reasoning and concealing omissions.
The gate applies a completeness and traceability checklist: every requirement must have a
representation, every symbol a definition, and coefficients and indices must be traceable to
the data. The check primarily intercepts invented entities (16\%) and omitted or
misinterpreted constraints (14\%). If an inconsistency emerges, the LLM first regenerates
only the affected part; if the check still fails, the expert corrects the formulation before
coding. Stage 2 also receives precautionary reviews following self-repair on difficult
problems.

\paragraph{Stage 3: coding and self-repair.}
The model is translated into Python/Gurobi and executed in a protected environment.
Self-repair uses verifiable interpreter or solver errors to correct the code for up to three
attempts (Madaan et al., 2023). The loop therefore does not rely solely on the LLM's judgment:
it restarts when an execution error occurs and stops when the code runs. If the code remains
unexecutable, a corrective handoff is triggered at Stage 3. If the solver returns
\texttt{INFEASIBLE}, \texttt{UNBOUNDED}, or no solution, self-verification instead returns to
the formulation and, if necessary, to the expert in Stage 2. The same loop handles Category
4 \emph{near-miss} violations (2\%), namely small and localized deviations from budget or
capacity thresholds, reserving human time for cases that cannot be closed automatically.

An additional \emph{precautionary review} is applied to high-difficulty problems. If a
solution passes Stage 4 only after one or more self-repair cycles, it is returned to Stage 2
before final acceptance. The expert compares the formulation and code with the problem
statement and may approve the output unchanged or correct it. In both cases, the intervention
counts as human time and a handoff; only an actual modification constitutes correction cost.

\paragraph{Stage 4: independent validation.}
Even when the code runs and the solver returns a solution, the output is not accepted without
verification. A programmatic validator separate from the generative model reads the raw
decision values, checks domains, integrality, and constraints, and recalculates the objective
using the original coefficients. It therefore assumes neither the value reported by the LLM
nor the \texttt{OPTIMAL} status to be correct, because that status concerns the constructed
model and does not guarantee consistency with the original problem statement. In the
benchmark, the recalculated value is also compared with the certified optimum within
$\varepsilon=0.1\%$. In real cases without ground truth, the validator can establish
feasibility and objective consistency. The solver certifies optimality only with respect to
the agreed model, whose correspondence with the operational problem remains the
responsibility of the expert and the organization.

The check produces three outcomes. If only the reported value is incorrect, it is corrected
automatically without a handoff. If a decision violates a requirement or the gap exceeds the
threshold, the gate rejects the output and the diagnosis is used to attribute the cause to
the formulation (Stage 2) or the code (Stage 3). The expert corrects the affected point and
returns control to the pipeline. If all checks are passed, the output is accepted without
intervention. This separation prevents the formulator from also being the sole judge and
makes silent errors explicit and manageable (Zheng et al., 2023).

\paragraph{Stage 5: feedback and dual memory.}
The fifth stage makes the expert's contribution cumulative. Specific corrections, such as a
coefficient associated incorrectly in a particular instance, feed \textbf{Episodic Memory}
as examples labeled by domain and error. Corrections that reflect a generalizable pattern
are abstracted into principles in \textbf{Semantic Memory}, organized according to
Table~\ref{tab:taxonomy}. For future problems, the pipeline retrieves the relevant content
and inserts it into the model context, with the aim of preventing the error from recurring
or reducing the work required to correct it. Memory guides generation but does not certify
the solution, which must still pass the preceding gates.

\subsection{Handoff points and rules}

The distinctive feature of the framework is that the transfer of control between machine and
expert is governed by explicit rules rather than improvisation. At each stage, the prescribed
automated action is attempted first. A handoff is triggered only if the condition remains
unresolved or the precautionary review rule applies. After the intervention, control returns
to the pipeline, which reruns the gates.

The rules distinguish three handoff types that differ in activation time and effect on the
metrics. \emph{Preventive} handoffs occur in Stages 1 and 2 before execution and correct the
text or formulation. \emph{Corrective} handoffs are activated by the checks in Stages 3 and
4 and are directed to Stage 2 or Stage 3 according to the diagnosed cause. \emph{Review}
handoffs are precautionary and may end with simple approval. They therefore contribute to
human time and the handoff rate, but to correction cost only when they produce an actual
modification. Table~\ref{tab:handoff} reports the complete correspondence between detected
condition, gate, and intervention.

\begin{table}[htbp]
\centering
\caption{Handoff rules: correspondence between detected condition, gate, and intervention.}
\label{tab:handoff}
\scriptsize
\begin{tabularx}{\textwidth}{@{}X L{3.0cm} X@{}}
\toprule
\textbf{Detected condition} & \textbf{Gate and stage} & \textbf{Automated action and handoff rule} \\
\midrule
Ambiguity, omission, or structural misunderstanding (64\%)
& Stage 1: enrichment
& Automatic clarification or enrichment; preventive handoff if ambiguity remains. \\
\addlinespace
Nonexistent entity or requirement without a counterpart (16\%)
& Stage 2: modeling
& Guided regeneration of the inconsistent part; preventive handoff if the mapping remains incomplete. \\
\addlinespace
Missing specific constraint or untraceable coefficient (14\%)
& Stage 2: modeling
& Targeted regeneration; preventive handoff if the inconsistency is not resolved. \\
\addlinespace
Python, \texttt{gurobipy}, or solver error; \emph{near miss} (2\%)
& Stage 3: coding and self-repair
& Up to three self-repair cycles; corrective handoff to Stage 3 if the code remains unexecutable. \\
\addlinespace
\texttt{INFEASIBLE}, \texttt{UNBOUNDED}, or no-solution outcome
& Stage 3 $\rightarrow$ Stage 2
& Self-verification of the formulation; corrective handoff to Stage 2 if the cause is not resolved. \\
\addlinespace
Inconsistent reported value, but feasible and optimal decisions
& Stage 4: validation
& Recalculation and automatic correction of the value; no handoff. \\
\addlinespace
Infeasible decisions or verified gap $> \varepsilon$
& Stage 4: validation
& Corrective handoff; return to Stage 2 or 3 according to the identified cause. \\
\addlinespace
Difficult problem validated after at least one self-repair
& Stage 4 $\rightarrow$ Stage 2
& Review handoff: approval or correction before acceptance. \\
\addlinespace
Recurring pattern after a correction
& Stage 5: dual memory
& Error and correction are recorded; the principle is reused in subsequent problems. \\
\bottomrule
\end{tabularx}
\end{table}

The rules pursue two design goals. The first is to intercept errors as early as possible:
structural misunderstanding, entity hallucination, and reasoning about specific constraints
together account for 94\% of violations and justify the preventive gates in Stages 1 and 2.
This does not mean that the expert must review every output: intervention occurs only when
automatic clarification or regeneration does not pass the gate. The second goal is to reduce
handoffs over time. As Semantic Memory accumulates principles, recurring errors can be
prevented before they require a new intervention.

\subsection{The five metrics}

\textbf{Accuracy} $A$ is the proportion of problems whose solution is correct, namely
feasible and no more than $\varepsilon$ away from the certified optimum. Let $z_p$ be the
verified objective value for problem $p$ and $z_p^{*}$ the certified optimum. The relative
gap is defined as
\begin{equation}
g_p = \frac{|z_p - z_p^{*}|}{|z_p^{*}|},
\qquad
\text{correct}_p = \begin{cases} 1 & \text{if feasible and } g_p \le \varepsilon,\\[2pt]
0 & \text{otherwise,}\end{cases}
\qquad
A = \frac{1}{N}\sum_{p=1}^{N} \text{correct}_p ,
\end{equation}
with $\varepsilon = 0.1\%$, consistently with OR-LLM-Agent and ConstraintBench, so that the
results are comparable with the literature. The gap is defined in absolute value and applies
to both minimization and maximization problems.

\textbf{Human time} $T$ is the total \emph{active} work time that the expert devotes to a
problem, summed across stages and timed. Let $T_{p,s}$ be the time spent on problem $p$ at
stage $s$:
\begin{equation}
T_p = \sum_{s} T_{p,s},
\qquad
T = \sum_{p=1}^{N} T_p .
\end{equation}
This is the quantity that the study seeks to minimize at equal accuracy, and precisely what
previous studies on complementarity had not measured.

\textbf{Efficiency} $E=A/T$ combines the two quantities in a single index, accuracy per unit
of human time, and is to be maximized. It is undefined when $T=0$: configurations with zero
human time are therefore reported separately through accuracy, machine time, and API cost,
without assigning them an artificial efficiency value.

The \textbf{handoff rate} $H_s$ is, for each stage $s$, the proportion of problems in which
that stage transfers control to the expert at least once:
\begin{equation}
H_s = \frac{n_s}{N},
\end{equation}
where $n_s$ is the number of problems in which at least one handoff directs the intervention
to stage $s$. Multiple interventions at the same stage on the same problem are counted only
once. The total number of handoffs and the duration of each intervention are nevertheless
recorded separately, because two configurations may involve the expert on the same number of
problems but require different amounts of time. The results distinguish preventive,
corrective, and review handoffs, because the same number of transfers may correspond either
to actual corrections or to simple approvals.

\textbf{Correction cost} $C$ is the active work time needed to transform an incorrect output
into a solution that passes validation. Reviews ending with simple approval contribute to
human time and the handoff rate, but not to correction cost. The cost is observed at two
levels: the \emph{instance cost}, namely the time spent correcting the current problem; and
the \emph{pattern-related cost}, namely the time devoted to an error category divided by the
number of subsequent problems on which memory reuses the same correction, avoiding or
shortening a new intervention. If a learned principle is successfully applied to multiple
problems, the average correction cost progressively decreases.

\subsection{Research hypotheses}

Each metric corresponds to a testable hypothesis.

\begin{description}[leftmargin=3.2em,style=nextline,font=\normalfont\itshape]
\item[H1. Accuracy.] The hybrid pipeline recovers the accuracy lost by pure automation:
Scenario C is significantly more accurate than the LLM alone and reaches at least the level
of the expert alone. This is the expected complementarity in terms of correctness.
\item[H2. Human time.] The pipeline reaches accuracy no lower than that of the expert alone
while using a fraction of the expert's time. This is the core of the study.
\item[H3. Efficiency.] At equal accuracy, the pipeline is more efficient than the expert alone
if it achieves a comparable result with less human time. Scenario B is not included in the
ratio $E=A/T$ and is compared separately.
\item[H4. Handoff.] Human intervention is concentrated in the stages responsible for most
errors, and the handoff rate decreases as memory accumulates.
\item[H5. Correction cost.] Correction cost decreases over time, not because the system sees
more examples, but because specific corrections are abstracted into principles reusable on
problems that share the same pattern.
\end{description}
\section{Experimental protocol}
\label{sec:protocol}

The design combines two levels of evidence. The first is a \emph{controlled benchmark} of
twenty integer and mixed-integer programming problems with complete descriptions, explicit
data, and certified optima. It supports a quantitative comparison of seven configurations
and, in a second phase, an ablation of the memory mechanism. The second is a \emph{real
application case} whose starting point is not a closed problem statement but an incomplete
operational description. The distinction is substantial: in the benchmark problems, the
difficulty lies in correctly translating a known specification; in the real case, it also
lies in \emph{constructing} that specification.

\subsection{Evaluation corpus}

The corpus comprises twenty original deterministic problems, ten of medium and ten of high
difficulty. All instances belong to integer linear programming and contain at least one
binary or integer variable; purely continuous formulations are excluded. This choice focuses
the experiment on problems in which decisions are indivisible, such as opening a facility,
selecting a project, activating a supplier, or assigning a shift, and in which a logical
error may radically alter the solution.

The instances are organized into ten \emph{domain pairs}: each medium problem M$j$ is matched
with a high-difficulty problem H$j$ that retains the application context but introduces a
richer structure, including more variables and constraints, couplings across periods or
products, shared capacities, logical relationships, and resilience requirements. The
comparison therefore does not confound difficulty with domain: within each area, it is
possible to observe how performance changes as the density of relationships that must remain
coherent increases (Table~\ref{tab:corpus}).

\begin{table}[htbp]
\centering
\caption{The ten domain pairs and the increase in complexity from the medium- to the
high-difficulty block.}
\label{tab:corpus}
\scriptsize
\begin{tabularx}{\textwidth}{@{}c L{2.1cm} X X@{}}
\toprule
\textbf{\#} & \textbf{Domain} & \textbf{Medium problem (M)} & \textbf{Extension in the high-difficulty problem (H)} \\
\midrule
01 & Facility location & Binary opening and assignment & Splittable flows, minimum loads, emissions, and geographic constraints \\
02 & Production & One period, setups, and integer lots & Four periods, inventories, balances, and shared setups \\
03 & Workforce & Assignment to six shifts & Full week, skills, rest, and rolling windows \\
04 & Transportation & Fleet composition & Fleet shared across routes and route-level activations \\
05 & Portfolio & Budget, dependencies, and incompatibilities & Three budgets, risk, and synergies to linearize \\
06 & Scheduling & Assignment to parallel machines & Sequencing, precedence, tardiness, and big-M disjunctions \\
07 & Procurement & One item, quality, and emissions & Three components, multisourcing, risk, and shared capacity \\
08 & Covering & Set covering with double coverage & Capacitated location, assignment, and backup \\
09 & Inventory & One product and fixed ordering costs & Three products, six periods, setups, and continuous overtime \\
10 & Networks & One integer flow & Two products and shared arc capacities \\
\bottomrule
\end{tabularx}
\end{table}

Difficulty is not defined by solver time, which remains negligible at this scale, but by
\emph{formulation difficulty}. Medium problems have a median of 11 variables and 11.5
constraints, whereas high-difficulty problems have 42 variables and 54.5 constraints. The
increase concerns mainly logical and intertemporal relationships, which
Section~\ref{sec:related_work} identifies as fragile for language models. Overall, the corpus
contains 546 variables and 654 constraints: seven purely binary problems, one with only
general integer variables, ten combining binary and integer variables, and two MILPs with
both discrete and continuous variables.

\subsection{Problem statements, ground truth, and contamination control}

Each problem statement presents the context, data, and a uniform task: define the
mathematical model, generate Python/Gurobi code, and report status, objective, and nonzero
decisions. This reduces prompt variability across domains.

The \emph{ground truth}, kept separate from the problem statements, contains the model,
domains, optimum, and at least one certified solution. HiGHS and Gurobi returned the same
optimum for every problem, with zero maximum violation within the adopted precision.

A response is correct if it is feasible for the original problem and reaches the optimum,
even when its decision vector differs from the archived one. Many instances have alternative
optima, so requiring equality with a single solution would classify equivalent decisions as
errors. The validator therefore checks the constraints and recalculates the objective from
the original coefficients rather than comparing vectors literally.

No actor receives the ground truth: the optimum and validator remain separate. Prompts
contain no solved examples, outputs are not passed between models, and each session starts
without history, except for the retrieval prescribed by dual memory.

\subsection{Language models and technology stack}

The three models cover different capacity and cost tiers (Table~\ref{tab:models}) to observe
how the value of collaboration changes with the base model, not to construct a general
ranking.

\begin{table}[htbp]
\centering
\caption{Language models included in the protocol.}
\label{tab:models}
\small
\begin{tabularx}{\textwidth}{@{}l l X@{}}
\toprule
\textbf{Tier} & \textbf{Model} & \textbf{Role in the design} \\
\midrule
Frontier & GPT-5.6 Sol & High-capacity reference for reasoning and code \\
Intermediate & Claude Sonnet 5 & Trade-off among capability, speed, and cost \\
Economy & DeepSeek V4 Flash & Low-cost model used to measure the value of HITL \\
\bottomrule
\end{tabularx}
\end{table}

Requests are sent through APIs rather than chat interfaces, excluding web access, code
execution, and prior histories. The script records every response, restricts routing to the
official providers, and disables fallbacks, keeping model version and configuration
verifiable.

The models receive the same task, \emph{high} reasoning, and a maximum of 24,000 tokens in
Scenarios B and C. The ablation uses 64,000 tokens in both conditions because a preliminary
test on the densest instances produced four consecutive truncations at 24,000 tokens and one
first-attempt completion at 64,000. Internal comparisons therefore use equal limits, whereas
the two experiments are not comparable on this dimension. For every execution, model,
provider, timestamp, prompt, response, tokens, latency, and cost are retained. Code is
executed separately with Python 3.11 and Gurobi 13.0.2 (Gurobi Optimization, 2025), without
certified solutions and with a 300-second limit that was never reached.

\subsection{The seven configurations and experimental sequence}

The three scenarios share the problem statement and solver; what changes is who constructs
and controls the formulation. The seven configurations comprise one human reference, three
autonomous systems, and three hybrid systems.

In \textbf{Scenario A}, the expert performs the entire process without LLM outputs. In
\textbf{Scenario B}, each LLM autonomously generates the formulation and code without
feedback, human intervention, or repair. In \textbf{Scenario C}, the LLM and solver operate
within the pipeline; the expert intervenes only on handoff, and every correction updates the
memory.

Each hybrid configuration starts with an empty memory that is separate for each model.
Actual corrections feed Episodic Memory and, when generalizable, Semantic Memory. Simple
approvals count as time and handoffs but do not update memory.

The sequence first observes the autonomous models, then constructs the human reference, and
finally evaluates the pipeline. Although the B outputs are produced before A, they remain
hidden from the expert. The handoff rules are then frozen. The hybrid configurations follow
the same predetermined and balanced order, with an interval after A to reduce immediate
recall.

In B, each problem-model pair has three independent replications: the first run is the
primary comparison, while the others measure variability. A and C have a single execution to
avoid confounding the system with human memory. The design comprises \textbf{180 autonomous
executions}, \textbf{20 expert-only solutions}, and \textbf{60 hybrid executions}.

\subsection{Metric measurement}

Accuracy is not equivalent to successful code execution. For each output, the protocol
separately records the \emph{pass rate}, equal to one when the program terminates and the
solver returns an interpretable status, and solution correctness. A solution is correct only
if it satisfies domains and constraints within numerical tolerance and if the
\emph{recalculated} objective value lies within $\varepsilon=0.1\%$ of the certified optimum.
To account for rounding, a constraint is considered satisfied when any violation is no
greater than $\tau=10^{-6}$, while an integer variable is accepted when its distance from the
nearest integer is no greater than $\tau_I=10^{-5}$.

Human time measures only the expert's \emph{active} time. In Scenario A it includes reading,
formulation, coding, correction, and verification. In Scenario C it starts when the system
performs a handoff and stops when the expert returns control to the pipeline. Provider
waiting time, solver execution, file loading, and nonoperational breaks are excluded. For
each intervention, the protocol records problem, model, stage, handoff type, action performed
(correction or approval), detected error, and duration.

\subsection{Design of the dual-memory ablation}

Hypothesis H5 does not merely require the pipeline to remember a previously seen case: it
requires a specific correction to be abstracted into a reusable principle and to reduce
human cost on \emph{new} problems that share the same pattern. Because memory is progressively
updated in Scenario C alongside all other mechanisms, the trend observed across the twenty
problems cannot causally attribute any improvement to memory. A comparison in which memory
is the only difference between conditions is therefore necessary.

The design introduces a second phase with five additional problems created \emph{after} the
error analysis. Each reproduces a pattern observed in the benchmark in a context with
different data and relationships. The problems are addressed under two paired conditions:
in $C_{\text{mem}}$, the pipeline can retrieve accumulated corrections; in $C_0$, it operates
with an empty memory. Model, prompt, solver, execution limits, handoff rules, and validation
criterion remain unchanged, so that access to memory is the only systematic difference. The
order of conditions is counterbalanced and recorded.

Evidence in favor of H5 requires joint signals. At equal accuracy, $C_{\text{mem}}$ must
reduce correction cost, human time, or handoff rate relative to $C_0$. In addition, every
avoided error must be traceable to a principle that was \emph{actually retrieved} from
memory. Given the small sample, a reduction is not treated as proof by itself: for each
improvement, the system must demonstrably have reused a correction learned from a previous
problem, distinguishing the memory effect from differences in difficulty or problem order.

\subsection{Reproducibility}

Reproducibility is supported by retaining the problem statements, certified solutions,
verification scripts, and complete experiment log. For every execution, the archive records
the problem, scenario, model, prompt, original response, generated code, solver result,
validation outcome, handoffs, and associated times. Every result reported in
Sections~\ref{sec:results} and~\ref{sec:memory} can therefore be traced to the specific
execution that generated it.

This material is publicly available at
\url{https://github.com/silviaalonzo/pipeline-hitl-ricerca-operativa}: problems, certified
solutions, experiment code, and complete execution traces. Repeating the calls does not
necessarily return the same responses because they depend on the version served by the
provider. Certification of the optima and validation of the solutions, which depend only on
the solver, remain fully repeatable.
\section{Controlled benchmark results}
\label{sec:results}

The analysis follows the logical order of the protocol. It begins with Scenario B because
the autonomous baseline shows which capabilities are already available without human
intervention and where automation stops. It then constructs the expert-only reference,
freezes the handoff rules on the basis of both results, and finally evaluates Scenario C.

\subsection{Integrity of the collected data}

Scenario B comprises 180 independent requests: twenty problems for three LLMs and three
replications, executed by alternating models and difficulty. Each response is autonomous and
contains no self-repair: the model receives neither the solution, execution results, nor
validation. Metadata and raw text were archived; two temporary transport errors required an
unchanged repetition of the call.

Because models use different names for the same decision, a deterministic alias
normalization, specific to each problem statement and uniform across replications, modifies
only variable names without altering values, code, or decisions.

Recertification starts from the raw files: for the 133 executable outputs, it reconstructs
the decisions, verifies feasibility, and recalculates the objective. Three outputs initially
rejected were found to be equivalent and correct under Section~\ref{sec:protocol}; no
operational value was modified.

\subsection{Scenario B: performance of autonomous models}

Table~\ref{tab:scenarioB} separates technical execution from correctness. The primary
indicator is first-run accuracy; accuracy across all 60 executions instead describes model
stability and does not replace the primary comparison.

\begin{table}[htbp]
\centering
\caption{Executability and accuracy of the three models in Scenario B.}
\label{tab:scenarioB}
\small
\begin{tabular}{@{}l c c c c@{}}
\toprule
\textbf{Model} & \textbf{Pass rate} & \textbf{Primary accuracy} & \textbf{Accuracy} & \textbf{Accuracy if} \\
 & \textbf{(60 runs)} & \textbf{run 1 (95\% CI)} & \textbf{(60 runs)} & \textbf{executable} \\
\midrule
GPT-5.6 Sol & 60/60 (100.0\%) & 20/20 (100.0\%) [83.9; 100.0] & 60/60 (100.0\%) & 100.0\% \\
Claude Sonnet 5 & 55/60 (91.7\%) & 18/20 (90.0\%) [69.9; \phantom{0}97.2] & 55/60 (91.7\%) & 100.0\% \\
DeepSeek V4 Flash & 18/60 (30.0\%) & \phantom{0}6/20 (30.0\%) [14.5; \phantom{0}51.9] & 18/60 (30.0\%) & 100.0\% \\
\bottomrule
\end{tabular}

\smallskip
{\footnotesize Brackets report the 95\% confidence interval for the proportion (Wilson
method).}
\end{table}

In the primary run, GPT solves 20 problems, Claude 18, and DeepSeek 6. Across the sixty trials
per model, the numbers of successes are 60, 55, and 18, respectively. Every executable
output matches the certified optimum: the 47 failures are truncations or execution errors,
not silently incorrect solutions. Pass rate and accuracy therefore coincide in the sample,
although they remain conceptually distinct. The result, limited to complete synthetic
problem statements of modest scale, shows the observed maximum for the frontier model and
substantial room for improvement for the other two.

\paragraph{Effect of difficulty.}
Difficulty does not affect the three tiers in the same way (Table~\ref{tab:difficulty}).
GPT-5.6 Sol maintains 100\% in both blocks. Claude Sonnet 5 solves all medium trials but falls
to 83.3\% in the high-difficulty block. DeepSeek V4 Flash falls from 56.7\% to 3.3\%: only
one of thirty difficult runs produces a complete and correct output.

DeepSeek does not produce an incorrect formulation, but often does not complete it: in 42 of
60 trials it exhausts the 24,000-token limit, 40 times before producing code. In the adopted
configuration, DeepSeek is therefore not reliable as an end-to-end system; this outcome must
nevertheless be interpreted in light of the applied token limit.

\begin{table}[htbp]
\centering
\caption{Accuracy by difficulty level (60 executions per model).}
\label{tab:difficulty}
\small
\begin{tabular}{@{}l c c c@{}}
\toprule
\textbf{Model} & \textbf{Medium difficulty (30 runs)} & \textbf{High difficulty (30 runs)} & \textbf{Change} \\
\midrule
GPT-5.6 Sol & 30/30 (100.0\%) & 30/30 (100.0\%) & \phantom{$-$}0.0 pp \\
Claude Sonnet 5 & 30/30 (100.0\%) & 25/30 (83.3\%) & $-$16.7 pp \\
DeepSeek V4 Flash & 17/30 (56.7\%) & \phantom{0}1/30 (3.3\%) & $-$53.3 pp \\
\bottomrule
\end{tabular}
\end{table}

\paragraph{Stability across replications.}
The aggregate percentages across the three replications are nearly identical
(Table~\ref{tab:replicas}): GPT achieves 20 successes in each, Claude varies between 18 and
19, and DeepSeek remains at 6 in all three. Replication does not alter the ranking and does
not suggest that the result depends on a single favorable draw.

\begin{table}[htbp]
\centering
\caption{Accuracy by replication and problem-level stability.}
\label{tab:replicas}
\small
\begin{tabular}{@{}l c c c c c@{}}
\toprule
\textbf{Model} & \textbf{Run 1} & \textbf{Run 2} & \textbf{Run 3} & \textbf{Solved at least} & \textbf{Solved in} \\
 & & & & \textbf{once out of 3} & \textbf{all runs} \\
\midrule
GPT-5.6 Sol & 20/20 & 20/20 & 20/20 & 20/20 (100\%) & 20/20 \\
Claude Sonnet 5 & 18/20 & 19/20 & 18/20 & 19/20 (95\%) & 18/20 \\
DeepSeek V4 Flash & \phantom{0}6/20 & \phantom{0}6/20 & \phantom{0}6/20 & \phantom{0}8/20 (40\%) & \phantom{0}5/20 \\
\bottomrule
\end{tabular}
\end{table}

At the problem level, GPT is always correct on twenty instances, Claude on eighteen, and
DeepSeek on five. DeepSeek is variable on three and always fails on twelve. Failures are
therefore concentrated in specific families. Three-attempt coverage, equal to 20, 19, and 8
problems, remains descriptive: selecting the best attempt after the fact would favor B over
A and C.

\paragraph{Machine time, tokens, and API cost.}
GPT is the most expensive but always correct. Claude costs on average 29\% of GPT and has the
lowest median latency. DeepSeek is the least expensive but also the slowest and least
operational, with an average of 23,237 tokens and 70\% of trials ending before code is
produced (Table~\ref{tab:costsB}).

\begin{table}[htbp]
\centering
\caption{Inference resources and cost of the autonomous baseline (60 executions per model).}
\label{tab:costsB}
\small
\begin{tabular}{@{}l c c c c c@{}}
\toprule
\textbf{Model} & \textbf{Median latency} & \textbf{Mean} & \textbf{Mean cost} & \textbf{Total} & \textbf{Cost per} \\
 & \textbf{[IQR], s} & \textbf{tokens} & \textbf{per run, \$} & \textbf{cost, \$} & \textbf{correct, \$} \\
\midrule
GPT-5.6 Sol & 139.3 [91.4; 180.4] & \phantom{0}8,435 & 0.2350\phantom{0} & 14.101 & 0.2350 \\
Claude Sonnet 5 & \phantom{0}40.8 [31.7; \phantom{0}79.2] & \phantom{0}7,752 & 0.0686\phantom{0} & \phantom{0}4.115 & 0.0748 \\
DeepSeek V4 Flash & 221.1 [193.3; 245.2] & 23,237 & 0.00631 & \phantom{0}0.379 & 0.0210 \\
\bottomrule
\end{tabular}
\end{table}

The three profiles create different expectations. With GPT, controls must preserve 100\%
without unnecessary handoffs. With Claude, selective intervention can close a small number
of errors. With DeepSeek, low API cost may be transferred into human work. Collaboration
must therefore justify expert time through a measurable improvement.

\subsection{Scenario A: the expert-only reference}

Scenario A measures the expert without assistance: the B outputs and certified optima remain
inaccessible during the trial. For each instance, reading, formulation, coding, and
verification are performed and timed separately; ground truth is used only afterward.

H04 and H07 show two opposite errors. In the former, an omitted coefficient makes the model
infeasible and is corrected in five minutes. In the latter, an incomplete formulation
produces working code and an apparently optimal solution. All models terminate with
\texttt{OPTIMAL} status, but validation lowers accuracy to 19/20 (95\%): even for the expert,
executability and correctness do not coincide (Table~\ref{tab:scenarioA}).

\begin{table}[htbp]
\centering
\caption{Scenario A results by difficulty level.}
\label{tab:scenarioA}
\small
\begin{tabular}{@{}l c c c c c c@{}}
\toprule
\textbf{Group} & \textbf{Problems} & \textbf{Pass rate} & \textbf{Correct} & \textbf{Accuracy} & \textbf{Human time} & \textbf{Mean time} \\
\midrule
Medium & 10 & 10/10 & 10/10 & 100.0\% & \phantom{0.}540 min & 54 min \\
High & 10 & 10/10 & \phantom{0}9/10 & \phantom{0}90.0\% & \phantom{0.}860 min & 86 min \\
\midrule
\textbf{Total} & \textbf{20} & \textbf{20/20} & \textbf{19/20} & \textbf{95.0\%} & \textbf{1,400 min} & \textbf{70 min} \\
\bottomrule
\end{tabular}
\end{table}

\paragraph{Nature of the only error.}
H07 requires each of three components to be purchased from at least two suppliers, with a
minimum lot of ten units per selected supplier. The model instead allows a supplier to be
counted without purchasing any units, so two components are actually served by a single
source. The solver returns \texttt{OPTIMAL} with a cost of 2,090, below the correct optimum
of 2,160, because it faithfully optimizes a model that represents the requirement
incompletely. Only comparison between the decisions and the problem statement reveals the
error.

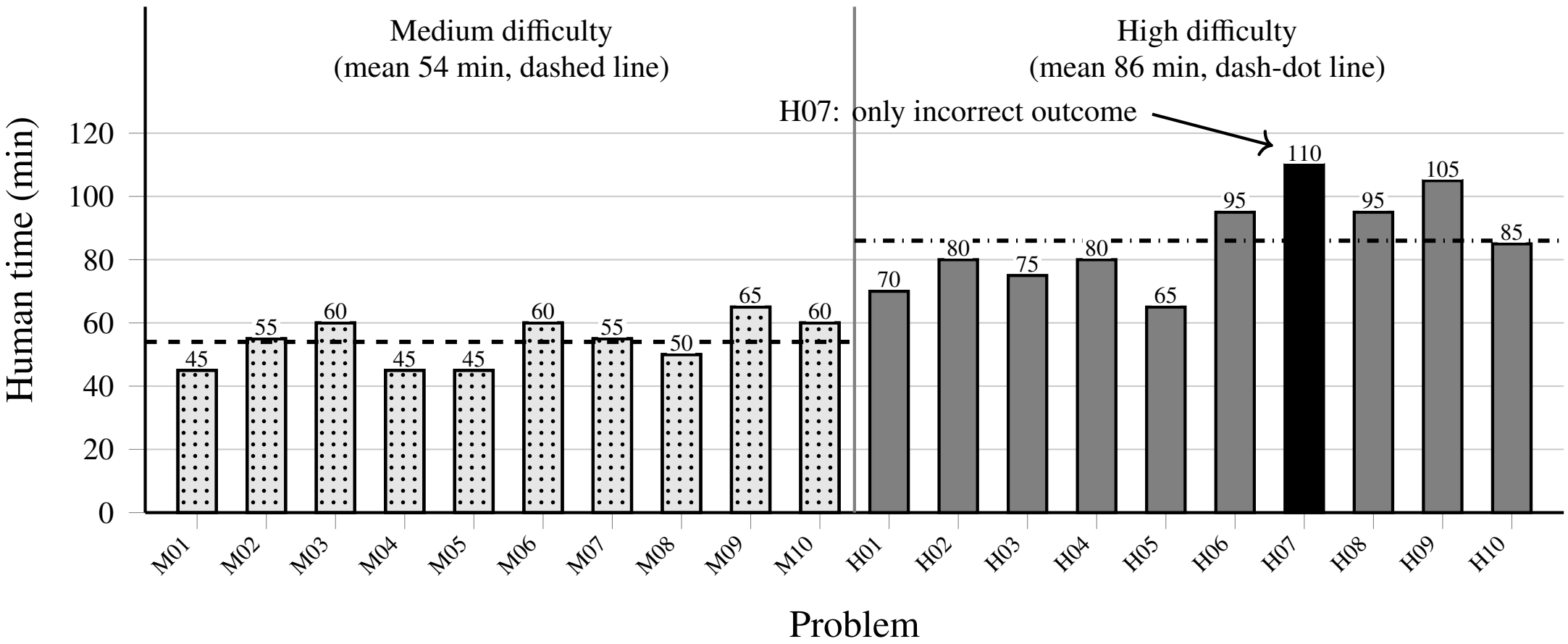
\begin{figure}[htbp]
\centering
\begin{tikzpicture}
\begin{axis}[bwbase,
  width=0.92\textwidth, height=6.2cm,
  ybar, bar width=10pt,
  xmin=0.25, xmax=20.75, ymin=0, ymax=160,
  ytick={0,20,40,60,80,100,120},
  xtick={1,2,3,4,5,6,7,8,9,10,11,12,13,14,15,16,17,18,19,20},
  xticklabels={M01,M02,M03,M04,M05,M06,M07,M08,M09,M10,%
               H01,H02,H03,H04,H05,H06,H07,H08,H09,H10},
  x tick label style={rotate=45, anchor=east, font=\tiny},
  xlabel={Problem}, ylabel={Human time (min)},
  nodes near coords, point meta=explicit symbolic,
  nodes near coords style={font=\tiny, fill=white, inner sep=0.6pt, anchor=south},
  clip=false]
\addplot[bwbar, fill=greypale, postaction={pattern=dots}] coordinates {
  (1,45)[45] (2,55)[55] (3,60)[60] (4,45)[45] (5,45)[45]
  (6,60)[60] (7,55)[55] (8,50)[50] (9,65)[65] (10,60)[60]};
\addplot[bwbar, fill=greymid] coordinates {
  (11,70)[70] (12,80)[80] (13,75)[75] (14,80)[80] (15,65)[65]
  (16,95)[95] (18,95)[95] (19,105)[105] (20,85)[85]};
\addplot[bwbar, fill=black] coordinates {(17,110)[110]};
\draw[greymid, line width=0.8pt] (axis cs:10.5,0) -- (axis cs:10.5,160);
\draw[black, dashed,  line width=1.1pt] (axis cs:0.25,54)  -- (axis cs:10.5,54);
\draw[black, dash dot, line width=1.1pt] (axis cs:10.5,86) -- (axis cs:20.75,86);
\node[font=\scriptsize, align=center] at (axis cs:5.4,146)
  {Medium difficulty\\(mean 54 min, dashed line)};
\node[font=\scriptsize, align=center] at (axis cs:15.6,146)
  {High difficulty\\(mean 86 min, dash-dot line)};
\node[font=\scriptsize, align=center] (h07) at (axis cs:12.0,126)
  {H07: only incorrect outcome};
\draw[->, black, line width=0.8pt] (h07.east) -- (axis cs:16.55,116);
\end{axis}
\end{tikzpicture}
\caption{Human time spent by the expert on the twenty problems in Scenario A; dashed lines
indicate the group mean.}
\label{fig:timeA}
\end{figure}

\paragraph{Human time and efficiency.}
The twenty problems require 1,400 minutes, or 70 per instance: $E_A=0.000679$, equal to 0.814
correct solutions per hour. The mean rises from 54 minutes for medium problems to 86 for
high-difficulty problems. H07, at 110 minutes, is the most expensive and the only incorrect
case (Figure~\ref{fig:timeA}).

Formulation and coding account for 815 minutes (58.2\%): the main cost is translation into
an executable model, not optimization, which requires only 0.1406 seconds overall. Final
verification, 265 minutes, checked consistency among code, written model, and solver outcome,
but not systematically between decisions and the problem statement. H07 shows the structural
limitation of reviewing one's own interpretation. Stage 4 separates the two roles and checks
requirements and feasibility. In the benchmark it also has access to the certified optimum,
which is absent in Scenario A. The conditions are therefore not comparable on the gap, but
they are comparable on requirement verification.

\subsection{Error diagnosis and freezing of the rules}

Errors from A and B are diagnosed before Scenario C and translated into common rules, which
are then frozen for all hybrid configurations.

Of the 47 failures in B, 43 (91.5\%) do not produce complete code and four (8.5\%) stop during
execution. All 133 outputs that reach the solver pass validation
(Table~\ref{tab:failures}).

\begin{table}[htbp]
\centering
\caption{Nature of the 47 failures observed in the 180 Scenario B executions.}
\label{tab:failures}
\small
\begin{tabular}{@{}l c c c c@{}}
\toprule
\textbf{Model} & \textbf{Truncated output} & \textbf{Execution} & \textbf{Executable but} & \textbf{Total} \\
 & \textbf{or no code} & \textbf{error} & \textbf{incorrect} & \\
\midrule
GPT-5.6 Sol & \phantom{0}0 & 0 & 0 & \phantom{0}0 \\
Claude Sonnet 5 & \phantom{0}1 & 4 & 0 & \phantom{0}5 \\
DeepSeek V4 Flash & 42 & 0 & 0 & 42 \\
\midrule
\textbf{Total} & \textbf{43 (91.5\%)} & \textbf{4 (8.5\%)} & \textbf{0} & \textbf{47} \\
\bottomrule
\end{tabular}
\end{table}

The 43 incomplete outputs, 42 from DeepSeek and one from Claude, reach the limit before code.
The four execution errors are instead localizable; recurrence on H10 across all three
replications indicates a coding pattern suitable for self-repair. Scenario A adds H04, a
visible Stage 3 error, and H07, a Stage 2 error that can be detected by comparing the solution
with the requirements. Validation therefore remains necessary even though all 133 executable
autonomous outputs are correct.

Stage 1 produces no errors because the problem statements are complete. The 43 truncations
instead precede the solution and add an operational class relevant to economy models to the
taxonomy: interrupted generation. To avoid a full review of every output, C applies identical
and frozen gates (Table~\ref{tab:gateC}): the expert intervenes only if correction does not
converge, validation fails, or precautionary review is triggered.

\begin{table}[htbp]
\centering
\caption{Gates and handoff rules applied in Scenario C, frozen before the hybrid trials and
identical for the three models.}
\label{tab:gateC}
\scriptsize
\begin{tabularx}{\textwidth}{@{}X X X@{}}
\toprule
\textbf{Detected condition} & \textbf{Automated action} & \textbf{Handoff} \\
\midrule
Missing data, ambiguous entities, or contradictory requirements
& Automatic enrichment of the description and new check
& Preventive at Stage 1 if ambiguity remains \\
\addlinespace
Incomplete formulation, undefined symbols, or requirement without a corresponding constraint
& Guided regeneration of only the inconsistent part
& Preventive at Stage 2 if the check continues to fail \\
\addlinespace
Truncated response or no extractable code
& New concise request limited to code; maximum three cycles
& Corrective at Stage 3 after the third failure \\
\addlinespace
Python, \texttt{gurobipy}, or solver error
& Traceback and code returned to the model; maximum three cycles
& Corrective at Stage 3 if the code remains unexecutable \\
\addlinespace
\texttt{INFEASIBLE}, \texttt{UNBOUNDED}, or no-solution model
& Self-verification of the formulation and new code generation
& Corrective at Stage 2 if the outcome is not resolved \\
\addlinespace
Infeasible solution or gap above 0.1\%
& Objective recalculation and localization of violated requirements
& Corrective, activated at Stage 4; intervention at Stage 2 or 3 according to the cause \\
\addlinespace
Feasible solution with gap $\le 0.1\%$, obtained on the first attempt
& Acceptance of the solution and recording of the outcome
& None \\
\addlinespace
Difficult problem with a valid solution obtained after at least one self-repair
& Human assurance review before final acceptance
& Review at Stage 2: approval or correction \\
\bottomrule
\end{tabularx}
\end{table}

Unlike B replications, self-repair cycles use the preceding error and involve the expert only
after the third failure. Stage 4 diagnoses without correcting: it returns formulation errors
to Stage 2 and coding errors to Stage 3.

Corrections then feed Episodic and Semantic Memory, initially empty and separate for each
LLM. Thresholds and cycles are identical, enabling measurement of the total cost of repairs,
handoffs, and human time for each model.

\subsection{Scenario C: the hybrid pipeline}

All sixty hybrid trials reach a feasible and optimal solution, 20/20 for each model, but
through different paths: GPT requires no repairs, Claude activates five repairs and three
handoffs, and DeepSeek activates twenty-three repairs and eight handoffs
(Table~\ref{tab:scenarioC}).

\begin{table}[htbp]
\centering
\caption{Final results of the three hybrid configurations.}
\label{tab:scenarioC}
\small
\begin{tabular}{@{}l c c c c c@{}}
\toprule
\textbf{Model} & \textbf{Correct} & \textbf{Repairs} & \textbf{Handoffs (rate)} & \textbf{Human time} & \textbf{Mean corr. cost} \\
\midrule
GPT-5.6 Sol & 20/20 (100\%) & \phantom{0}0 & 0 (0\%) & \phantom{00}0 min & n.a. \\
Claude Sonnet 5 & 20/20 (100\%) & \phantom{0}5 & 3 (15\%) & \phantom{0}50 min & 16.7 min \\
DeepSeek V4 Flash & 20/20 (100\%) & 23 & 8 (40\%) & 120 min & 17.0 min \\
\bottomrule
\end{tabular}
\end{table}

The expert intervenes in eleven trials (18.3\%). Claude requires three corrections and 50
minutes. DeepSeek requires five corrections (85 minutes) and three approvals without changes
(35 minutes). Mean correction cost excludes the latter reviews.

\begin{table}[htbp]
\centering
\caption{Distribution of handoffs by stage and intervention type.}
\label{tab:handoffC}
\small
\begin{tabular}{@{}l c c c c c c@{}}
\toprule
\textbf{Model} & \textbf{Stage 2} & \textbf{Stage 3} & \textbf{Corrections} & \textbf{Approvals} & \textbf{Corr. time} & \textbf{Review time} \\
\midrule
GPT-5.6 Sol & 0 & 0 & 0 & 0 & \phantom{00}0 min & \phantom{0}0 min \\
Claude Sonnet 5 & 3 (15\%) & 0 & 3 & 0 & \phantom{0}50 min & \phantom{0}0 min \\
DeepSeek V4 Flash & 5 (25\%) & 3 (15\%) & 5 & 3 & \phantom{0}85 min & 35 min \\
\midrule
\textbf{Total} & \textbf{8 (13.3\%)} & \textbf{3 (5.0\%)} & \textbf{8} & \textbf{3} & \textbf{135 min} & \textbf{35 min} \\
\bottomrule
\end{tabular}
\end{table}

The eight transfers to Stage 2 are reviews following self-repair, five with correction and
three with approval. The three Stage 3 transfers are corrective. No preventive handoffs
emerge because the problem statements are complete. Ten of the eleven interventions concern
difficult problems: the rate rises from 3.3\% to 33.3\%.

\begin{figure}[htbp]
\centering
\begin{tikzpicture}
\begin{groupplot}[group style={group size=2 by 1, horizontal sep=1.9cm},
  bwbase, height=5.0cm, ybar,
  xtick={1,2,3},
  xticklabels={GPT-5.6 Sol, Claude Sonnet 5, DeepSeek V4 Flash},
  x tick label style={rotate=18, anchor=east, font=\tiny},
  enlarge x limits=0.28,
  nodes near coords, nodes near coords style={font=\tiny, anchor=south}]

\nextgroupplot[width=0.56\textwidth, bar width=11pt,
  ymin=0, ymax=118, ytick={0,20,40,60,80,100},
  ylabel={Accuracy (\%)},
  point meta=explicit symbolic,
  legend style={at={(0.5,1.17)}, anchor=north, legend columns=2},
  clip=false]
\addplot[draw=black, line width=0.8pt, fill=greypale,
         postaction={pattern=north east lines}]
  coordinates {(1,100)[100] (2,90)[90] (3,30)[30]};
\addlegendentry{Scenario B}
\addplot[draw=black, line width=0.8pt, fill=greydark]
  coordinates {(1,100)[100] (2,100)[100] (3,100)[100]};
\addlegendentry{Scenario C}

\nextgroupplot[width=0.40\textwidth, bar width=15pt,
  ymin=0, ymax=134, ytick={0,20,40,60,80,100,120},
  ylabel={Human time in Scenario C (min)},
  clip=false]
\addplot[draw=black, line width=0.8pt, fill=greylight, bar shift=0pt,
         postaction={pattern=crosshatch}]
  coordinates {(1,0) (2,50) (3,120)};
\end{groupplot}
\end{tikzpicture}
\caption{Accuracy in Scenarios B and C and human time required by the three hybrid
configurations.}
\label{fig:BvsC}
\end{figure}
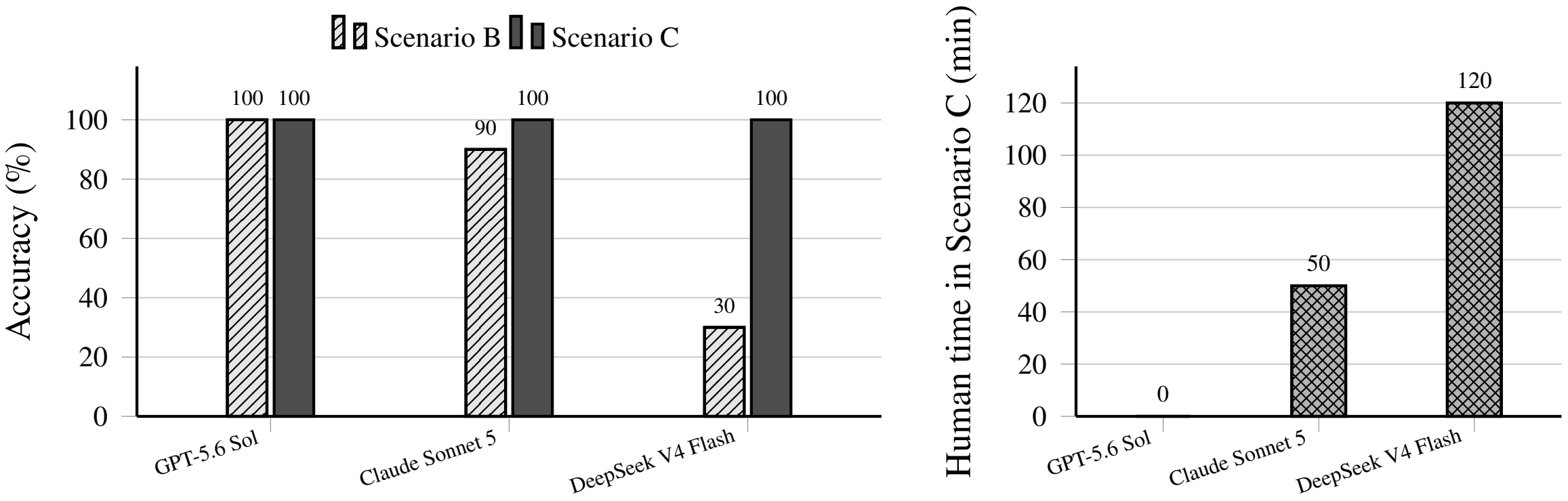

The distribution follows the baseline (Figure~\ref{fig:BvsC}): GPT activates no
interventions, two of Claude's three handoffs correspond to its primary errors, and all eight
DeepSeek handoffs correspond to previous failures. The gates therefore concentrate control
on the most fragile instances.

GPT maintains 100\% with zero human time. Claude recovers two problems in 50 minutes, and
DeepSeek recovers fourteen in 120 minutes. Both the benefit and the human cost therefore rise
as initial reliability decreases. With DeepSeek, five repairs avoid a handoff and three
require only approval. API costs and human time remain separate because no hourly rate is
defined.

\paragraph{Evolution of dual memory.}
GPT accumulates no content. Claude records three episodes and principles and retrieves them
on three problems. DeepSeek records five and consults memory on fourteen problems, for
eighteen retrievals (Table~\ref{tab:memory}). The mechanism is therefore actually used.

\begin{table}[htbp]
\centering
\caption{Memory growth and retrieval across the sequence of twenty problems.}
\label{tab:memory}
\small
\begin{tabular}{@{}l c c c c c@{}}
\toprule
\textbf{Model} & \textbf{Epis./sem. entries} & \textbf{Problems with} & \textbf{Handoffs} & \textbf{Handoffs} & \textbf{Human time} \\
 & & \textbf{retrieval} & \textbf{1--10} & \textbf{11--20} & \textbf{1--10 / 11--20} \\
\midrule
GPT-5.6 Sol & 0 / 0 & \phantom{0}0 & 0 & 0 & \phantom{0}0 / \phantom{0}0 min \\
Claude Sonnet 5 & 3 / 3 & \phantom{0}3 & 0 & 3 & \phantom{0}0 / 50 min \\
DeepSeek V4 Flash & 5 / 5 & 14 & 3 & 5 & 50 / 70 min \\
\bottomrule
\end{tabular}
\end{table}

\begin{figure}[htbp]
\centering
\begin{tikzpicture}
\begin{groupplot}[group style={group size=1 by 2, vertical sep=0.5cm,
    x descriptions at=edge bottom},
  bwbase, width=0.92\textwidth, height=4.0cm,
  xmin=0.5, xmax=20.9,
  xtick={1,2,3,4,5,6,7,8,9,10,11,12,13,14,15,16,17,18,19,20},
  xticklabels={M10,H03,M07,H02,M01,H05,M09,H08,M02,H06,%
               M05,H07,M04,H09,M06,H01,M03,H04,M08,H10},
  x tick label style={rotate=45, anchor=east, font=\tiny}]

\nextgroupplot[ymin=-0.3, ymax=8.6, ytick={0,1,2,3,4,5},
  ylabel={Principles in\\Semantic Memory}, ylabel style={align=center},
  legend style={at={(0.02,0.98)}, anchor=north west, legend columns=2,
                /tikz/every even column/.append style={column sep=10pt}}]
\addplot[const plot, greymid, dashed, line width=1.5pt] coordinates {
  (1,0)(2,0)(3,0)(4,0)(5,0)(6,0)(7,0)(8,0)(9,0)(10,0)
  (11,0)(12,1)(13,1)(14,1)(15,1)(16,2)(17,2)(18,2)(19,2)(20,3)(21,3)};
\addlegendentry{Claude Sonnet 5}
\addplot[const plot, black, line width=1.5pt] coordinates {
  (1,0)(2,1)(3,1)(4,2)(5,2)(6,2)(7,2)(8,2)(9,2)(10,2)
  (11,2)(12,3)(13,3)(14,4)(15,4)(16,4)(17,5)(18,5)(19,5)(20,5)(21,5)};
\addlegendentry{DeepSeek V4 Flash}
\addlegendimage{only marks, mark=square*, mark size=2.2pt,
                mark options={fill=greymid, draw=black, line width=0.7pt}}
\addlegendentry{Handoff - Claude Sonnet 5}
\addlegendimage{only marks, mark=*, mark size=2.2pt,
                mark options={fill=black, draw=black, line width=0.7pt}}
\addlegendentry{Handoff - DeepSeek V4 Flash}

\nextgroupplot[ymin=-6, ymax=130, ytick={0,20,40,60,80,100,120},
  ylabel={Cumulative human\\time (min)}, ylabel style={align=center},
  xlabel={Problem (sequence order)}]
\addplot[const plot, greymid, dashed, line width=1.5pt] coordinates {
  (1,0)(2,0)(3,0)(4,0)(5,0)(6,0)(7,0)(8,0)(9,0)(10,0)
  (11,0)(12,20)(13,20)(14,20)(15,20)(16,35)(17,35)(18,35)(19,35)(20,50)(21,50)};
\addplot[const plot, black, line width=1.5pt] coordinates {
  (1,0)(2,20)(3,20)(4,40)(5,40)(6,50)(7,50)(8,50)(9,50)(10,50)
  (11,50)(12,70)(13,70)(14,85)(15,85)(16,100)(17,110)(18,110)(19,110)(20,120)(21,120)};
\addplot[only marks, mark=square*, mark size=2.2pt,
         mark options={fill=greymid, draw=black, line width=0.7pt}]
  coordinates {(12,20)(16,35)(20,50)};
\addplot[only marks, mark=*, mark size=2.2pt,
         mark options={fill=black, draw=black, line width=0.7pt}]
  coordinates {(2,20)(4,40)(6,50)(12,70)(14,85)(16,100)(17,110)(20,120)};
\end{groupplot}
\end{tikzpicture}
\caption{Growth of Semantic Memory and cumulative human time across the sequence of twenty
problems; points indicate handoffs.}
\label{fig:memory}
\end{figure}
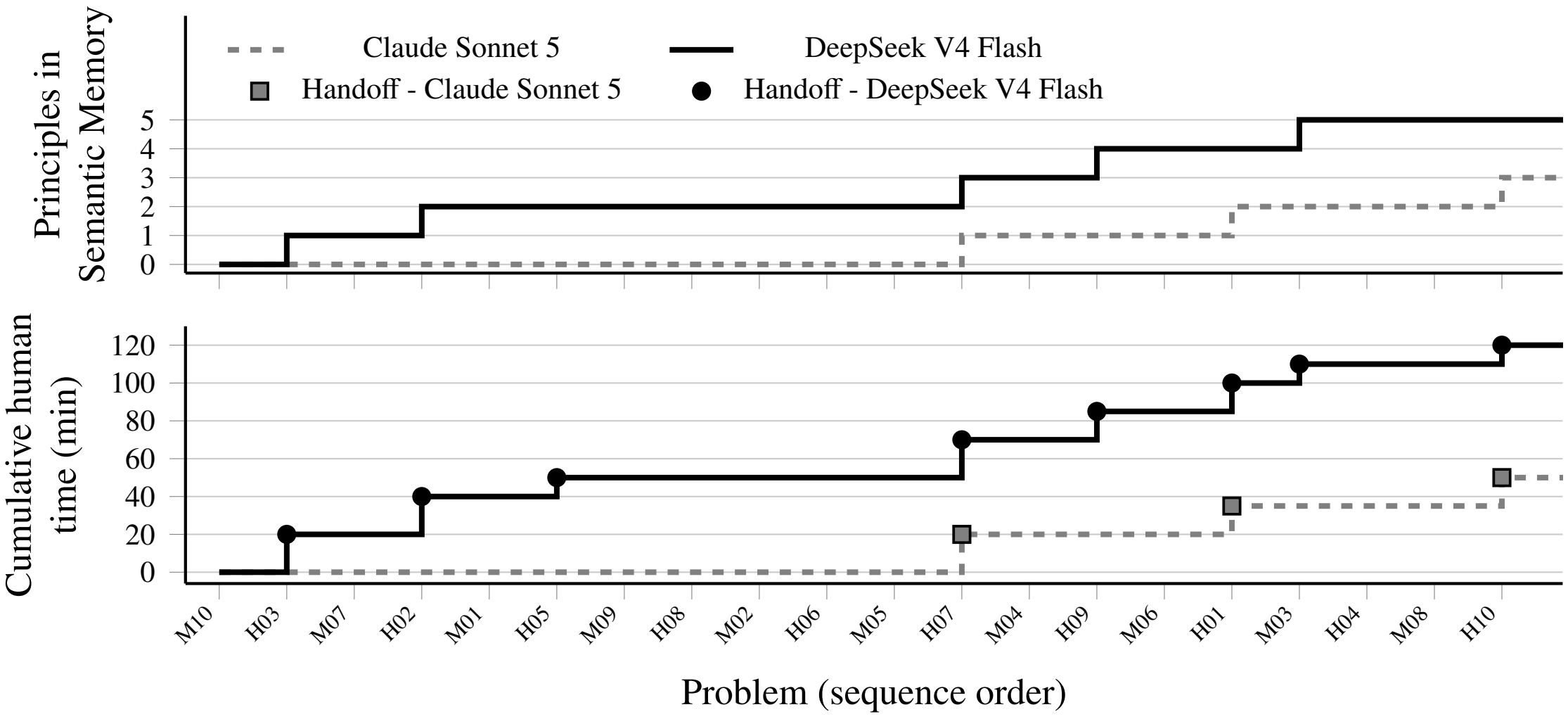

The sequence does not isolate the memory effect (Figure~\ref{fig:memory}): the problems are
different, and handoffs do not decrease in the second half. H5 therefore remains open and is
tested in Section~\ref{sec:memory}.

\subsection{Overall comparison and assessment of H1--H4}

Table~\ref{tab:comparison} brings together the seven configurations. For B it considers the
primary run, and for C it also includes repairs. Efficiency is undefined when human time is
zero.

\begin{table}[htbp]
\centering
\caption{Comparison of the seven experimental configurations.}
\label{tab:comparison}
\small
\begin{tabular}{@{}l c c c c c c@{}}
\toprule
\textbf{Configuration} & \textbf{Correct} & \textbf{Accuracy} & \textbf{Human time} & \textbf{$T$ red. vs A} & \textbf{Correct/hour} & \textbf{API cost} \\
\midrule
A: expert only & 19/20 & \phantom{0}95\% & 1,400 min & n.a. & \phantom{0}0.814 & n.a. \\
\midrule
B: GPT & 20/20 & 100\% & \phantom{0.00}0 min & n.a. & n.a. & \$ 4.541 \\
B: Claude & 18/20 & \phantom{0}90\% & \phantom{0.00}0 min & n.a. & n.a. & \$ 1.089 \\
B: DeepSeek & \phantom{0}6/20 & \phantom{0}30\% & \phantom{0.00}0 min & n.a. & n.a. & \$ 0.127 \\
\midrule
C: GPT & 20/20 & 100\% & \phantom{0.00}0 min & 100.0\% & n.a. & \$ 1.657 \\
C: Claude & 20/20 & 100\% & \phantom{0.0}50 min & \phantom{0}96.4\% & 24.0 & \$ 1.038 \\
C: DeepSeek & 20/20 & 100\% & \phantom{0.}120 min & \phantom{0}91.4\% & 10.0 & \$ 0.635 \\
\bottomrule
\end{tabular}
\end{table}

C reaches 100\% with all models and also corrects H07. Claude and DeepSeek reduce A's 1,400
minutes to 50 and 120, respectively, while GPT requires no intervention. The gates therefore
remain inactive when unnecessary and recover the errors of less reliable models. Efficiency
rises from 0.814 correct solutions per hour for A to 24.0 for Claude and 10.0 for DeepSeek,
increases of 29.5 and 12.3 times. For GPT, the ratio is undefined because $T=0$.

\begin{table}[htbp]
\centering
\caption{Assessment of hypotheses H1--H4 on the controlled corpus.}
\label{tab:outcomeH}
\small
\begin{tabularx}{\textwidth}{@{}l L{4.2cm} X@{}}
\toprule
\textbf{Hypothesis} & \textbf{Outcome} & \textbf{Observed evidence} \\
\midrule
H1. Accuracy & Model-dependent support & C maintains GPT at 100\%, raises Claude from 90\% to 100\%, and DeepSeek from 30\% to 100\%. \\
\addlinespace
H2. Human time & Supported & At equal or higher accuracy, C reduces $T$ by 96.4\% with Claude and 91.4\% with DeepSeek; GPT requires no handoff. \\
\addlinespace
H3. Efficiency & Supported for configurations with $T>0$ & Efficiency increases 29.5 times with Claude and 12.3 times with DeepSeek; for GPT, $A/T$ is undefined. \\
\addlinespace
H4. Handoff & Partially supported & Eight of eleven handoffs (72.7\%) fall in Stages 1--2, all in Stage 2; no temporal decrease in interventions emerges across the twenty problems. \\
\bottomrule
\end{tabularx}
\end{table}

H1 depends on the model: the margin is large for DeepSeek, small for Claude, and zero for GPT,
which is already at 100\%. H2 is supported by all configurations, and H3 by those with $T>0$.
H4 is supported in its spatial component: 72.7\% of handoffs fall in Stages 1--2, entirely in
Stage 2 within this corpus. The temporal component and H5 require the ablation.

\paragraph{Selection of the final configuration.}
All hybrid configurations reach 100\%. Because the primary criterion is minimizing human
time, GPT-5.6 Sol is selected for the real case in Section~\ref{sec:case_study}.
\section{Dual-memory ablation and assessment of H5}
\label{sec:memory}

In Scenario C, dual memory operates together with all other pipeline components, so the
results in Section~\ref{sec:results} do not isolate its specific contribution. Moreover,
the fact that handoffs do not progressively decrease is not sufficient to conclude that
memory is ineffective: the twenty problems differ in domain and structure, and a stored
correction can provide an advantage only when the same error type recurs. Establishing
whether correction reuse truly reduces human work therefore requires a comparison in which
the presence of memory is the only difference between the observed conditions.

The ablation uses the memory built by the DeepSeek V4 Flash configuration. This choice serves
an experimental purpose and does not alter the selection of GPT-5.6 Sol for the real case.
DeepSeek is the only model that produced five actual corrections and five distinct semantic
principles across the twenty problems, making it possible to associate each principle with a
new problem and test transfer beyond the originating instance.

\subsection{From observed patterns to five new problems}

The five additional problems were constructed after Scenario C was completed. Each reproduces
a single structural core that emerged from a correction, but changes the application context,
data, and ancillary relationships. The model therefore cannot merely repeat the previous
solution, but must recognize the general rule and apply it to a different formulation
(Table~\ref{tab:pattern}). The five original corrections required 85 minutes of human work:
two emerged in Stage 2 during formulation review and three in Stage 3 after automatic cycles
had failed to produce complete code.

\begin{table}[htbp]
\centering
\caption{From Scenario C corrections to the patterns used to test transfer.}
\label{tab:pattern}
\scriptsize
\begin{tabularx}{\textwidth}{@{}L{1.7cm} X X L{2.2cm}@{}}
\toprule
\textbf{Origin} & \textbf{Observed error or correction} & \textbf{Stored principle} & \textbf{New problem} \\
\midrule
H03 · Stage 2 \newline 20 min
& An individual requirement was represented as an aggregate limit.
& Impose a separate constraint for each subject when the requirement is individual.
& L01 · Routes and mixed fleet \\
\addlinespace
H02 · Stage 3 \newline 20 min
& The output did not contain complete code; the correction reconstructed balances and setups.
& Make initial inventory, interperiod balances, and minimum--maximum links between production and setup explicit.
& L02 · Production and inventory \\
\addlinespace
H07 · Stage 2 \newline 20 min
& The representation of available pairs and links between quantities and activations was inadequate.
& Create variables only for allowed pairs and link quantity, use of the pair, and resource activation.
& L03 · Qualified plants \\
\addlinespace
H09 · Stage 3 \newline 15 min
& The output did not contain complete code; the correction reconstructed balances, setups, and overtime.
& Link periods through balances; make overtime limited and costly; link lots to setups.
& L04 · Multi-product production \\
\addlinespace
M03 · Stage 3 \newline 10 min
& The output did not contain complete code; the correction represented unavailability and coverage.
& Explicitly exclude prohibited pairs and impose separate coverage for each activity.
& L05 · Inspectors and audits \\
\bottomrule
\end{tabularx}
\end{table}

All new instances are high difficulty (Table~\ref{tab:instancesL}) and require formulation of
the mathematical model, generation of Python/Gurobi code, and reporting of nonzero decisions.
The problem statements given to the model contain only text and data. The originating
problem, associated principle, and certified solution remain separate and are not included in
the prompt.

\begin{table}[htbp]
\centering
\caption{Characteristics of the five additional instances.}
\label{tab:instancesL}
\small
\begin{tabularx}{\textwidth}{@{}c L{4.4cm} L{3.2cm} X@{}}
\toprule
\textbf{ID} & \textbf{Context and class} & \textbf{Size} & \textbf{Tested pattern} \\
\midrule
L01 & Urban distribution with a mixed fleet, binary IP & 136 var. · 43 constr. \newline optimum 394 & Individual long-route limits for each electric vehicle \\
\addlinespace
L02 & Multi-period production and inventory, integer MILP & \phantom{0}72 var. · 94 constr. \newline optimum 8,134.8 & Initial inventory, intertemporal balances, and production--setup link \\
\addlinespace
L03 & Sourcing from qualified suppliers, integer MILP & \phantom{0}74 var. · 134 constr. \newline optimum 2,770 & Allowed pairs and links among quantity, use, and activation \\
\addlinespace
L04 & Multi-product production with overtime, integer MILP & 102 var. · 126 constr. \newline optimum 9,077.6 & Balances by product and period, setups, and overtime capacity \\
\addlinespace
L05 & Assignment of inspectors to audits, binary IP & 190 var. · 83 constr. \newline optimum 371 & Prohibited combinations and exact coverage of each audit \\
\bottomrule
\end{tabularx}
\end{table}

For each instance, the reference optimum was computed and recertified with Gurobi. Before the
experiments, each problem was also checked to ensure that it could genuinely test the
associated principle. A deliberately incorrect version of the model was built by omitting
the fundamental constraint, and the resulting solution either violated the problem statement
or differed from the certified optimum. This preliminary check shows that the problem can in
fact distinguish correct from incorrect application of the stored principle.

\subsection{Conditions $C_{\text{mem}}$ and $C_0$}

$C_{\text{mem}}$ uses a frozen copy of DeepSeek's memory: five episodes without the complete
formulation or optimum, and five concise principles whose retrieved identifiers are recorded
in the log. $C_0$ instead declares that no previous corrections exist. Memories remain fixed:
new interventions are recorded but not reused, thereby isolating the effect of previously
accumulated knowledge.

Two replications per problem and condition produce twenty observations. The condition order
is alternated in the first replication and reversed in the second, and every execution uses
a new session. Because the instances are difficult, a solution obtained after self-repair is
returned to Stage 2 for review. The intervention counts as human time, but as correction cost
only if it changes the formulation or code.

Validation, attempts, handoffs, human time, and actual corrections are recorded. Tokens,
latency, and API cost are secondary. The comparison is both aggregate and problem-specific.

\subsection{Results}

Both conditions reach 100\% accuracy, with ten correct solutions out of ten. Memory therefore
does not change final result quality, but reduces the work needed to obtain it
(Table~\ref{tab:ablation}).

\begin{table}[htbp]
\centering
\caption{Aggregate results for the two conditions (5 problems $\times$ 2 replications).}
\label{tab:ablation}
\small
\begin{tabular}{@{}l c c c c c@{}}
\toprule
\textbf{Condition} & \textbf{Accuracy} & \textbf{Repairs} & \textbf{Handoffs} & \textbf{Human time} & \textbf{Correction cost} \\
\midrule
$C_0$ & 10/10 (100\%) & 4 & 4 & 70 min & 0 min \\
$C_{\text{mem}}$ & 10/10 (100\%) & 1 & 1 & 20 min & 0 min \\
\midrule
\textbf{Change} & \textbf{0 pp} & $\mathbf{-75\%}$ & $\mathbf{-75\%}$ & $\mathbf{-71.4\%}$ & \textbf{n.a.} \\
\bottomrule
\end{tabular}
\end{table}

At equal accuracy, $C_{\text{mem}}$ reduces human time from 70 to 20 minutes ($-71.4\%$) and
both repairs and handoffs from four to one ($-75\%$). API calls, cost, and latency also
decrease, but remain secondary measures. The measured times concern reviews rather than
corrections: in all five handoffs, automation had already produced a correct solution and the
expert approved it unchanged. Correction cost is therefore zero in both conditions; what
decreases is the human verification load.

\paragraph{Effects on individual problems.}
The benefit is not uniform (Table~\ref{tab:ablationByProblem}). For L01 it appears in both
replications and eliminates 30 minutes. For L02 and L05 it appears in one of two replications,
saving 20 minutes per problem. L03 remains neutral because neither condition requires
intervention.

\begin{table}[htbp]
\centering
\caption{Ablation outcome by problem (two replications per condition). Time is expressed in
minutes of active expert work.}
\label{tab:ablationByProblem}
\small
\begin{tabular}{@{}l c c c c c c@{}}
\toprule
 & \multicolumn{2}{c}{\textbf{Handoffs}} & \multicolumn{2}{c}{\textbf{Human time}} & \multirow{2}{*}{\textbf{Difference}} & \multirow{2}{*}{\textbf{Replications with benefit}} \\
\cmidrule(lr){2-3}\cmidrule(lr){4-5}
\textbf{ID} & $C_0$ & $C_{\text{mem}}$ & $C_0$ & $C_{\text{mem}}$ & & \\
\midrule
L01 & 2 & 0 & 30 & \phantom{0}0 & $-30$ & 2 out of 2 \\
L02 & 1 & 0 & 20 & \phantom{0}0 & $-20$ & 1 out of 2 \\
L03 & 0 & 0 & \phantom{0}0 & \phantom{0}0 & \phantom{$-$}0 & no errors in either \\
L04 & 0 & 1 & \phantom{0}0 & 20 & $+20$ & technical truncation \\
L05 & 1 & 0 & 20 & \phantom{0}0 & $-20$ & 1 out of 2 \\
\midrule
\textbf{Total} & \textbf{4} & \textbf{1} & \textbf{70} & \textbf{20} & $\mathbf{-50}$ & \textbf{4 pairs out of 10} \\
\bottomrule
\end{tabular}
\end{table}

For L04, by contrast, one $C_{\text{mem}}$ response is truncated before the code. The next
attempt reaches the optimum but requires the prescribed 20-minute review. The intervention
therefore results from truncation, not from an error introduced by memory.

\subsection{Assessment of H5}

H5 receives \emph{partial} support. At equal accuracy, memory reduces human time, repairs,
and handoffs. The more restrictive formulation of the hypothesis concerning \emph{correction
cost} is not confirmed, because no execution required an actual human modification. Memory
reduces the review load, not, as far as can be observed here, the time needed to correct an
error. The benefit is also concentrated: it appears in four of ten pairs, while in five both
conditions solve the problem on the first attempt and in the only unfavorable pair the
intervention results from output truncation. Memory must therefore be evaluated over the
entire sequence, not by expecting improvement on every call.

The boundaries of the result are clear: five synthetic problems, two replications each, one
LLM, one expert, and a frozen memory containing five principles. This isolates the reuse
effect but says nothing about retrieval from much larger and more heterogeneous archives.
Within these limits, two implications remain. An expert correction does not exhaust its
value on the problem in which it originates, and stored principles \emph{guide} the model
without \emph{certifying} the solution, as the L04 truncation shows. Independent validation
and gates therefore remain essential even when memory is available.
\section{Application to a real planning case}
\label{sec:case_study}

The benchmark starts from complete problem statements. The application case instead starts
from an oral description of a need in which hard requirements, preferences, uncertain data,
and missing information have not yet been separated.\footnote{The case was proposed by an
unnamed partner organization that did not transfer its data. The model is therefore
parametric and contains no confidential information.} The LLM must propose an initial
architecture without inventing data, while making assumptions, gaps, and questions for the
expert explicit.

As Table~\ref{tab:testVsCase} summarizes, the case is not part of the quantitative comparison.
It tests pipeline transferability when the specification must be constructed jointly with the
organization.

\begin{table}[htbp]
\centering
\caption{Methodological difference between benchmark problems and the real application case.}
\label{tab:testVsCase}
\small
\begin{tabularx}{\textwidth}{@{}L{2.6cm} X X@{}}
\toprule
\textbf{Dimension} & \textbf{Benchmark problems} & \textbf{Real case} \\
\midrule
Initial text & Complete and controlled & Operational, potentially incomplete or ambiguous \\
\addlinespace
LLM task & Translate a known specification & Make requirements explicit and propose a formulation \\
\addlinespace
Ground truth & Certified optimum and known model & Not available in advance \\
\addlinespace
Validation & Feasibility and gap relative to the optimum & Technical validation on a synthetic sample; no quantitative comparison possible \\
\addlinespace
Role in the study & Quantitative comparison of the three scenarios & Application-level assessment of the final pipeline \\
\bottomrule
\end{tabularx}
\end{table}

\subsection{The problem}

The case concerns a group that acquires and coordinates small enterprises specializing in
the installation, maintenance, and repair of technical systems, including electrical,
plumbing, lifting, and automation systems. Planning in these organizations still depends
largely on the tacit knowledge of owners and more experienced employees. Management systems
make some information available, but the knowledge required to decide whom to send, when,
and with which resources is not collected in a single structured system.

The problem is to build and update the intervention calendar by choosing, for each job, the
team, day, and starting time. The decision must simultaneously consider technician skills
and availability, vehicles and equipment, access windows, distances and travel times,
weather conditions, precedence relations, urgency, customer preferences, and organizational
compatibility. The desired horizon is four weeks, but the plan must be updated frequently:
appointments close to execution should be protected, while the more distant portion can be
recalculated when requests, absences, weather, or traffic change.

The pipeline first translates this need into distinct decision elements, separating what
must be decided from what constrains the decision and what merely guides it
(Table~\ref{tab:need}). In the controlled benchmark, this step had already been performed
by the problem statement; here it is the most delicate part of the work.

\begin{table}[htbp]
\centering
\caption{Translation of the operational need into decision elements.}
\label{tab:need}
\small
\begin{tabularx}{\textwidth}{@{}L{2.9cm} X X@{}}
\toprule
\textbf{Area} & \textbf{Relevant information} & \textbf{Role in the plan} \\
\midrule
Interventions & Type, duration, priority, due date, mandatory status, location & Determine what to schedule and with what urgency \\
\addlinespace
Technicians and teams & Skills, availability, company affiliation, compatibility, and preferences & Identify technically and organizationally suitable teams \\
\addlinespace
Resources and context & Vehicles, equipment, access, weather, traffic, and travel times & Exclude infeasible assignments and compare the remaining ones \\
\addlinespace
Plan continuity & Previous calendar, frozen appointments, and manager reviews & Update the plan without unnecessarily changing existing commitments \\
\bottomrule
\end{tabularx}
\end{table}

The expected output is not a simple list of appointments. The system must collect and check
the data, build the optimization model, have the solver solve it, and return a readable
calendar, any excluded interventions, the main reasons, and the decisions requiring manager
confirmation. In the absence of organizational data, the work develops this structure in
parametric form and verifies its operation only on a synthetic sample.

\subsection{The two compared modes}

The comparison concerns two ways of using the same model, GPT-5.6 Sol, selected in
Section~\ref{sec:results}. They differ only in the construction process. Inputs were kept
separate to prevent the corrections produced in Scenario C from contaminating Scenario B,
and Scenario C starts again from the original inputs without using the autonomous report as
a basis.

In \textbf{Scenario B}, the model received only the meeting recording, the supplied
transcript, an automatic control transcript, and the requirement to produce an agent capable
of collecting relevant data and optimizing scheduling. The expert's separate notes were not
included, and no comment on formulation quality was provided. The model autonomously
generated a report and a parametric Python/Gurobi prototype, accompanied by the data schema
and a synthetic sample.

In \textbf{Scenario C}, the same materials were supplemented by notes collected during the
meeting and processed through the framework's five stages. Stage 1 reconstructed an evidence
matrix, distinguishing facts that emerged from the conversation from choices still requiring
confirmation. Because the business language did not separate hard constraints, preferences,
and forecast data, the gate activated a preventive handoff, the first observed in the entire
study, and the expert clarified these categories before mathematical formulation. In Stage
2, the expert verified the model, corrected ambiguities, and separated the implementable core
from possible future extensions.

Stages 3 and 4 turned the formulation into a usable prototype and subjected it to independent
validation. The validator reconstructs the calendar from raw decisions, checks the
constraints, and recalculates the objective without accepting the value reported by the
scheduler. Stage 5 records the introduced corrections and separately retains reusable
principles only after confirmation.

Human review produced four focused but substantial changes, all linked to requirements that
the conversation left implicit.

\begin{enumerate}[label=(\alph*),leftmargin=2.2em]
\item \emph{Team-level preference.} In the initial formulation, customer preference was
assigned only to the technician with the highest score, making the composition of the rest
of the team irrelevant. The review redefined it as the mean over the entire assigned team.
This changes the objective function and would not emerge from any feasibility check.
\item \emph{Frozen appointments made mandatory.} Commitments already communicated to the
customer were strongly penalized but not binding. They were moved among the hard
requirements because a plan that reschedules a confirmed appointment is operationally
unusable regardless of its cost.
\item \emph{Persistence of human decisions.} Approvals, rejections, changes, and revocations
were made persistent across successive executions, so that a new run cannot silently erase
or re-propose a still-valid managerial decision.
\item \emph{Explicit decision queue.} A separate list was added for choices that the model
cannot make autonomously, so that the manager knows not only what the system has decided but
also what remains to be decided.
\end{enumerate}

The first two changes concern the mathematical formulation and correspond to typical Stage 2
interventions. The last two instead concern how the model fits into the decision process and
would have no counterpart in a controlled benchmark, where there is no manager who approves,
rejects, or revokes.

\subsection{Mathematical formulation}

The model is a candidate-based binary problem. For each intervention, it generates feasible
combinations of team, day, and time, from which the solver makes simultaneous selections.

\paragraph{Sets and feasible candidates.}
Let $J$ be the interventions, $K$ the teams, $D$ the days, $S$ the time slots, and $T$, $R$,
and $G$ the technicians, resources, and skills, respectively. For each intervention $j$, a
candidate is the tuple
\begin{equation}
c = (k, d, s), \qquad k \in K,\ d \in D,\ s \in S,
\end{equation}
and belongs to $C_j$ only if it satisfies hard requirements: horizon and access windows,
duration, team size and skills, availability of technicians and resources, intercompany
policies, weather, reachability, frozen appointments, and managerial decisions. Let
$A=\{(j,c):j\in J,c\in C_j\}$ denote the possible assignments, $E$ the incompatible pairs,
and $P$ the precedences. This preprocessing reduces the model and leaves the solver with the
global coordination of alternatives that compete for people or resources.

\paragraph{Parameters.}
For each $j$, define priority $p_j$, mandatory status $m_j$, buffered duration $q_j$, release
date $r_j$, due date $\text{due}_j$, and latest date $l_j$. For each $(j,c)$, $L_{jc}$ measures
lateness, $V_{jc}$ and $W_{jc}$ are proxies for travel and weather risk, $F_{jc}$ and $H_{jc}$
penalize preference and team incompatibility, $X_{jc}$ indicates an intercompany team, and
$B_{jc}$ a change from the previous plan. Nonnegative weights $\alpha$ express the
organization's priorities. Let $T_{k(c)}$ be the technicians on the team and
$f_{jt}\in[0,1]$ the customer's preference for technician $t$. The revision defines
\begin{equation}
F_{jc} = 1 - \frac{\sum_{t \in T_{k(c)}} f_{jt}}{|T_{k(c)}|}.
\end{equation}
A team that is preferred on average therefore receives a lower cost. If preferences are not
used, $F_{jc}=0$.

\paragraph{Decision variables.}
\begin{equation}
x_{jc} \in \{0,1\} \quad \forall j \in J,\ c \in C_j,
\qquad\qquad
u_j \in \{0,1\} \quad \forall j \in J .
\end{equation}
$x_{jc}$ selects combination $c$ for intervention $j$; $u_j$ indicates that a deferrable
intervention remains outside the calendar.

\paragraph{Objective function.}
Define each candidate's cost as
\begin{equation}
\omega_{jc} = \alpha_L L_{jc} + \alpha_V V_{jc} + \alpha_W W_{jc} + \alpha_F F_{jc}
            + \alpha_H H_{jc} + \alpha_X X_{jc} + \alpha_B B_{jc},
\end{equation}
and minimize
\begin{equation}
\min\ Z \;=\; \sum_{j \in J} \big(\alpha_U + \alpha_P\, p_j\big)\, u_j
\;+\; \sum_{j \in J} \sum_{c \in C_j} \omega_{jc}\, x_{jc} .
\end{equation}
The first sum penalizes unassigned interventions, especially high-priority ones. The second
compares candidates in terms of timeliness, travel, weather, compatibility, preferences, and
stability. Hard requirements remain outside the objective and cannot be compensated.

\paragraph{Constraints.}
Each intervention is scheduled once or declared unscheduled:
\begin{equation}
\sum_{c \in C_j} x_{jc} + u_j = 1 \qquad \forall j \in J .
\end{equation}
For mandatory interventions $J^M$ and frozen interventions $J^F$, the second option is
prohibited:
\begin{equation}
u_j = 0 \qquad \forall j \in J^M \cup J^F .
\end{equation}
For frozen appointments, the generator retains only the approved combination and removes
rejected ones, making human decisions persistent.

$E$ collects assignments that share technicians or resources and overlap, or that do not
allow sufficient travel time:
\begin{equation}
x_{jc} + x_{ic'} \leq 1 \qquad \forall\, \big((j,c),(i,c')\big) \in E .
\end{equation}
The constraint concerns specific alternatives, leaving other teams or times available. If
$i$ must precede $j$, the successor can be selected only together with the predecessor:
\begin{equation}
u_i \leq u_j \qquad \forall\, (i,j) \in P .
\end{equation}
Pairs that violate the required temporal separation are added to $E$. If a mandatory
intervention cannot be scheduled, the model does not relax the requirements but reports
infeasibility.

\paragraph{Calendar updating.}
The rolling horizon produces up to four weeks of plans, freezes the portion close to
execution, and recalculates the later portion when requests, absences, urgency, weather, or
traffic change. The penalty $B_{jc}$ limits marginally advantageous changes. The optimum
applies to the data and weights of a single execution. $V_{jc}$ approximates the
base-intervention-base trip, and the prototype does not solve a complete routing problem.
Finally, the weights require calibration and approval by the organization.

\subsection{What the case shows and does not show}

Because the organization did not transfer its data, both proposals remained parametric:
\textbf{no quantitative comparison between Scenario B and Scenario C was performed on this
case}, and any empirical superiority of the hybrid pipeline in a real context therefore
remains unverified. What the case documents is the \emph{point} of expert intervention: the
four implicit requirements listed above emerged through the preventive handoff in Stage 1,
the first observed in the study. When the specification is not given but must be constructed,
human intervention moves upstream of formulation, where the controlled benchmark could not
observe it.
\section{Discussion}
\label{sec:discussion}

\subsection{Answer to the research question}

On the examined corpus, Scenario C reaches 100\% accuracy with all three models, outperforming
the expert alone (95\%) and two of the three autonomous baselines, while using at most 8.6\%
of the human time of the manual reference. The result does not identify one universally best
configuration. It shows that the pipeline can remain automated when the checks are passed
and involve the expert only when the intervention can change the outcome. With the less
capable models, it recovers errors using 3.6\% and 8.6\% of manual time. The advantage of
hybrid intelligence therefore derives from the selective division of labor, not merely from
the coexistence of person and technology (Dellermann et al., 2019).

The 100\% achieved by the frontier model shows that the expert need not always intervene.
The silent error in H07 and the failures of the other models nevertheless show that a single
source of judgment is insufficient. The pipeline adapts control to observed fragility
(Raisch and Krakowski, 2021). A hybrid system should therefore be evaluated through human
time and the proportion of solutions that pass independent validation, not only through the
price of calls, consistently with Shneiderman's Human-Centered AI perspective (2020).

\subsection{Limitations}

The results must be interpreted within the boundaries of the experimental design, and six
limitations should be stated explicitly.

\emph{Corpus.} The twenty problems are synthetic and designed to be verifiable, but are
smaller and more explicit than many industrial applications. The absence of preventive
handoffs in the benchmark follows precisely from the completeness of the problem statements,
not from the absence of the corresponding rule, as the real case later showed.

\emph{Single expert.} Human time is measured for one person and may reflect that person's
experience, working pace, and progressive learning. The precautions adopted, namely time
recorded separately by intervention and stage, an interval between Scenario A and Scenario C,
and random order of the hybrid configurations, reduce the learning effect but cannot
eliminate it.

\emph{Construction of Scenario C.} Handoff rules were defined after analyzing errors made on
the same twenty problems subsequently used to evaluate the hybrid pipeline. The benchmark
results therefore constitute an \emph{internal} evaluation of the framework.

\emph{Output ceiling.} In Scenarios B and C, the protocol sets a 24,000-token output limit
for every response, identical across the three models to make the results comparable. The
constraint does not affect them equally: GPT-5.6 Sol never reaches it, Claude Sonnet 5 reaches
it twice in sixty runs and only once fails to deliver code as a result, while DeepSeek V4
Flash reaches it forty-two times.

For DeepSeek, the sets of failures and truncations coincide, because all forty-two failures
are truncations and none is an incorrect formulation. The result therefore also measures the
available budget rather than model capability alone. With a higher ceiling, some failures
would not have occurred, at the price of greater cost per call.

\emph{Model evolution.} The observed values remain tied to the versions available during the
experiment and do not constitute a permanent ranking. Exact identifiers, configurations,
dates of every call, and original responses were retained precisely to make any future
change interpretable.

\emph{Ablation and application case.} The ablation concerns five problems, two replications,
one model, and a frozen snapshot of five principles. It shows that reusing relevant
corrections can reduce review work, but does not evaluate retrieval quality when the archive
contains many heterogeneous experiences. The application case, in turn, involved no
quantitative comparison because the organization did not transfer its data. Pipeline
transferability to a real context is therefore documented at the process level rather than
the performance level.

\subsection{Future work}

A first direction is to replicate the comparison on larger corpora, industrial-scale
problems, multiple experts, and additional model families, measuring not only mean time but
also variability among analysts, decision quality under incomplete information, and the
economic cost of avoided errors. A prospective field study could compare, over a defined
period, the plan produced by the pipeline with the ordinary process, filling the gap left by
the application case presented here.

A second direction concerns dual memory. Longer sequences would make it possible to observe
whether the benefit persists as the number of principles grows, compare retrieval
strategies, and introduce procedures for updating or retiring rules that are no longer valid.
Memory should also preserve the provenance, scope, and approval of each principle, turning it
into governed knowledge rather than a simple archive of instructions.

A third direction concerns gate calibration. In this study, gates were fixed once and
applied identically to all three models. Thresholds, the maximum number of self-repair cycles,
and the scope of precautionary review are actually design parameters, and the results suggest
that their optimal values depend on the model tier. With the frontier model, the three-cycle
limit was never reached, whereas with the economy model twenty-three repairs avoided nine
human interventions on fourteen errors. A dedicated study could estimate when another
automated cycle ceases to be worthwhile relative to an immediate handoff, turning a fixed
rule into an adaptive policy.

A fourth direction is to extend the framework beyond integer and mixed-integer programming.
Independent validation in Stage 4 rests on the ability to reconstruct feasibility and the
objective value deterministically from raw decisions. Determining whether and how this
property is preserved in stochastic, nonlinear, or multiobjective optimization, where
feasibility may be probabilistic and the optimum nonunique, is necessary before transferring
the pipeline to those problem classes.

\section{Conclusions}

Morris (1967) described modeling as an art grounded in experience and the ability to
recognize analogies among problems. The advent of LLMs does not make that diagnosis obsolete:
it accelerates production of a first formulation but does not eliminate the need to
understand what the model represents, verify what the solver solves, and assume
responsibility for the decision. Expertise does not disappear; the point at which it is used
changes.

This study designed and evaluated a hybrid LLM--expert pipeline that treats human time as the
primary variable, brought all three examined configurations to 100\% accuracy using a
fraction of the time required by manual modeling, and showed through ablation that reusing
accumulated corrections further reduces the review load. The advantage therefore does not
lie in always adding an expert to the process, but in building a process that knows
\emph{when} to call the expert, \emph{what} to ask, and \emph{how} to preserve the value of
the intervention: the machine automates what can be verified, while the expert safeguards
what requires understanding, responsibility, and judgment.
\section*{References}
\addcontentsline{toc}{section}{References}

\begingroup
\small
\sloppy
\setlength{\parindent}{-0.6cm}
\setlength{\leftskip}{0.6cm}
\setlength{\parskip}{0.45em}

AhmadiTeshnizi, A., Gao, W., and Udell, M. (2024). OptiMUS: Scalable Optimization Modeling with
(MI)LP Solvers and Large Language Models. \emph{Proceedings of the 41st International
Conference on Machine Learning (ICML 2024)}, PMLR 235, 577--596.
\url{https://proceedings.mlr.press/v235/ahmaditeshnizi24a.html}

Baek, J., Fu, Y., Ma, W., and Peng, T. (2026). \emph{AI Agents for Inventory Control:
Human--LLM--OR Complementarity}. arXiv:2602.12631.
\url{https://arxiv.org/abs/2602.12631}

Bansal, G., Wu, T., Zhou, J., Fok, R., Nushi, B., Kamar, E., Ribeiro, M. T., and Weld, D. S.
(2021). Does the Whole Exceed its Parts? The Effect of AI Explanations on Complementary Team
Performance. \emph{Proceedings of the 2021 CHI Conference on Human Factors in Computing
Systems (CHI '21)}, art.\ 81, 1--16.
\url{https://doi.org/10.1145/3411764.3445717}

Dellermann, D., Ebel, P., Söllner, M., and Leimeister, J. M. (2019). Hybrid Intelligence.
\emph{Business \& Information Systems Engineering}, 61(5), 637--643.
\url{https://doi.org/10.1007/s12599-019-00595-2}

Duan, Y., Hu, Y., and Jiang, J. (2025). \emph{Ask, Clarify, Optimize: Human--LLM Agent
Collaboration for Smarter Inventory Control}. arXiv:2601.00121.
\url{https://arxiv.org/abs/2601.00121}

Gao, Z., Ge, A., Berenbeim, A. M., Bastian, N. D., and Sala, F. (2026). OR-LLM-Bench: A Pipeline
for Scalable and Verifiable Text-to-Optimization Synthesis. \emph{3rd Workshop on Navigating
and Addressing Data Problems for Foundation Models (DATA-FM), ICLR 2026}.
\url{https://openreview.net/forum?id=g3fH6lKMi1}

Gurobi Optimization, LLC (2025). \emph{Gurobi Optimizer Reference Manual, version 13.0}.
\url{https://docs.gurobi.com/projects/optimizer/en/13.0/}

Huang, C., Tang, Z., Hu, S., Jiang, R., Zheng, X., Ge, D., Wang, B., and Wang, Z. (2025). ORLM:
A Customizable Framework in Training Large Models for Automated Optimization Modeling.
\emph{Operations Research}, 73(6), 2986--3009.
\url{https://doi.org/10.1287/opre.2024.1233}

Lewis, P., Perez, E., Piktus, A., Petroni, F., Karpukhin, V., et al. (2020).
Retrieval-Augmented Generation for Knowledge-Intensive NLP Tasks. \emph{Advances in Neural
Information Processing Systems 33 (NeurIPS 2020)}, 9459--9474.
\url{https://arxiv.org/abs/2005.11401}

Lyu, V., Sreenivasan, K., Moorjani, S., Polyzotis, A., Havens, S., Carbin, M., Bendersky, M.,
Zaharia, M., and Chen, X. (2026). \emph{MemAlign: Building Better LLM Judges From Human Feedback
With Scalable Memory}. Databricks Engineering Blog, February 3, 2026.
\url{https://www.databricks.com/blog/memalign-building-better-llm-judges-human-feedback-scalable-memory}

Madaan, A., Tandon, N., Gupta, P., Hallinan, S., Gao, L., et al. (2023). Self-Refine: Iterative
Refinement with Self-Feedback. \emph{Advances in Neural Information Processing Systems 36
(NeurIPS 2023)}.
\url{https://arxiv.org/abs/2303.17651}

Morris, W. T. (1967). On the Art of Modeling. \emph{Management Science}, 13(12),
B-707--B-717.
\url{https://doi.org/10.1287/mnsc.13.12.B707}

Mosqueira-Rey, E., Hernández-Pereira, E., Alonso-Ríos, D., Bobes-Bascarán, J., and
Fernández-Leal, Á. (2023). Human-in-the-loop machine learning: a state of the art.
\emph{Artificial Intelligence Review}, 56(4), 3005--3054.
\url{https://doi.org/10.1007/s10462-022-10246-w}

Mostajabdaveh, M., Yu, T. T. L., Dash, S. C. B., Ramamonjison, R., Byusa, J. S., Carenini, G.,
Zhou, Z., and Zhang, Y. (2025). Evaluating LLM Reasoning in the Operations Research Domain with
ORQA. \emph{Proceedings of the AAAI Conference on Artificial Intelligence}, 39(23),
24902--24910.
\url{https://doi.org/10.1609/aaai.v39i23.34673}

Mozannar, H., and Sontag, D. (2020). Consistent Estimators for Learning to Defer to an Expert.
\emph{Proceedings of the 37th International Conference on Machine Learning (ICML 2020)},
PMLR 119, 7076--7087.
\url{https://proceedings.mlr.press/v119/mozannar20b.html}

Raisch, S., and Krakowski, S. (2021). Artificial Intelligence and Management: The
Automation--Augmentation Paradox. \emph{Academy of Management Review}, 46(1), 192--210.
\url{https://doi.org/10.5465/amr.2018.0072}

Ramamonjison, R., Li, H., Yu, T., He, S., Rengan, V., Banitalebi-Dehkordi, A., Zhou, Z., and
Zhang, Y. (2022a). Augmenting Operations Research with Auto-Formulation of Optimization Models
From Problem Descriptions. \emph{Proceedings of the 2022 Conference on Empirical Methods in
Natural Language Processing: Industry Track}, 29--62.
\url{https://doi.org/10.18653/v1/2022.emnlp-industry.4}

Ramamonjison, R., Yu, T., Li, R., Li, H., Carenini, G., Ghaddar, B., He, S., Mostajabdaveh,
M., Banitalebi-Dehkordi, A., Zhou, Z., and Zhang, Y. (2022b). NL4Opt Competition: Formulating
Optimization Problems Based on Their Natural Language Descriptions. \emph{Proceedings of the
NeurIPS 2022 Competitions Track}, PMLR 220, 189--203.
\url{https://proceedings.mlr.press/v220/ramamonjison23a.html}

Shinn, N., Cassano, F., Gopinath, A., Narasimhan, K., and Yao, S. (2023). Reflexion: Language
Agents with Verbal Reinforcement Learning. \emph{Advances in Neural Information Processing
Systems 36 (NeurIPS 2023)}.
\url{https://arxiv.org/abs/2303.11366}

Shneiderman, B. (2020). Human-Centered Artificial Intelligence: Reliable, Safe \& Trustworthy.
\emph{International Journal of Human--Computer Interaction}, 36(6), 495--504.
\url{https://doi.org/10.1080/10447318.2020.1741118}

Tso, J., Schmittou, P., Huynh, Q., and Hutchins, J. (2026). \emph{ConstraintBench: Benchmarking
LLM Constraint Reasoning on Direct Optimization}. arXiv:2602.22465.
\url{https://arxiv.org/abs/2602.22465}

Wei, J., Wang, X., Schuurmans, D., Bosma, M., Ichter, B., et al. (2022). Chain-of-Thought
Prompting Elicits Reasoning in Large Language Models. \emph{Advances in Neural Information
Processing Systems 35 (NeurIPS 2022)}, 24824--24837.
\url{https://arxiv.org/abs/2201.11903}

Xiao, Z., Zhang, D., Wu, Y., Xu, L., Wang, Y., Han, X., Fu, X., Zhong, T., Zeng, J., Song, M.,
and Chen, G. (2024). Chain-of-Experts: When LLMs Meet Complex Operations Research Problems.
\emph{The Twelfth International Conference on Learning Representations (ICLR 2024)}.
\url{https://openreview.net/forum?id=HobyL1B9CZ}

Zhang, B., Luo, P., Yang, G., Soong, B.-H., and Yuen, C. (2025). \emph{OR-LLM-Agent: Automating
Modeling and Solving of Operations Research Optimization Problems with Reasoning LLM}.
arXiv:2503.10009.
\url{https://arxiv.org/abs/2503.10009}

Zheng, L., Chiang, W.-L., Sheng, Y., Zhuang, S., Wu, Z., et al. (2023). Judging LLM-as-a-Judge
with MT-Bench and Chatbot Arena. \emph{Advances in Neural Information Processing Systems 36
(NeurIPS 2023), Datasets and Benchmarks Track}.
\url{https://arxiv.org/abs/2306.05685}

\endgroup

\end{document}